\documentclass[11pt]{amsart}
\usepackage{amsmath,amssymb,amsfonts,amsthm}
\usepackage{enumerate}
\usepackage[mathscr]{eucal}
\usepackage{graphicx}
\usepackage{tikz}
\usetikzlibrary{arrows.meta}
\usepackage[final,tracking=false]{microtype}
\usepackage[pdftex,bookmarksnumbered,bookmarksopen,colorlinks,
            citecolor=blue,linkcolor=blue,urlcolor=blue]{hyperref}
\allowdisplaybreaks[2]
\newtheorem{theorem}{Theorem}[section]
\newtheorem{lemma}[theorem]{Lemma}
\theoremstyle{remark}
\newtheorem*{remark}{Remark}
\numberwithin{equation}{section}

\newcommand{\R}{\mathbb R}
\newcommand{\Z}{\mathbb Z}
\newcommand{\C}{\mathbb C}
\newcommand{\T}{\mathbb T}
\newcommand{\B}{\mathcal B}
\newcommand{\CC}{\mathcal C}
\newcommand{\RR}{\mathcal R}
\newcommand{\EE}{\mathcal E}
\newcommand{\GG}{\mathcal G}
\newcommand{\DD}{\mathcal D}
\newcommand{\HH}{\mathcal H}
\newcommand{\F}{\mathcal F}
\newcommand{\wh}{\widehat}
\newcommand{\eps}{\varepsilon}
\newcommand{\lc}{\lesssim}
\newcommand{\one}{\mathbf 1}
\newcommand{\lift}[1]{\widetilde{#1}}
\newcommand{\dd}{\,\mathrm{d}}
\newcommand{\Be}{\begin{equation}}
\newcommand{\Ee}{\end{equation}}
\DeclareMathOperator{\supp}{supp}
\DeclareMathOperator{\diag}{diag}
\DeclareMathOperator{\dist}{dist}
\newcommand{\arxiv}[1]{\href{https://arxiv.org/abs/#1}{arXiv:#1}}
\hypersetup{pdftitle={Sharp endpoint decoupling for the paraboloid in three dimensions},
 pdfauthor={Xudong Lai and Shixiang Xu},
 pdfsubject={Fourier decoupling, weighted rectangles and entropy}}

\begin{document}
\title[Sharp endpoint decoupling for the paraboloid]{Sharp endpoint decoupling for the\\
paraboloid in three dimensions}

\author{Xudong Lai}
\address{Xudong Lai: Institute for Advanced Study in Mathematics,
\newline\hspace*{\parindent}Harbin Institute of Technology, Harbin, 150001, People's Republic of China}
\email{\href{mailto:xudonglai@hit.edu.cn}{xudonglai@hit.edu.cn}}

\author{Shixiang Xu}
\address{Shixiang Xu: Harbin Institute of Technology, People's Republic of China}
\email{\href{mailto:2022110271@stu.hit.edu.cn}{2022110271@stu.hit.edu.cn}}


\begin{abstract}
In this paper, we prove that the best constant in the $\ell^2(L_4)$
decoupling inequality for the paraboloid in $\R^3$ is of order
$(1+\log N)^{1/4}$ for caps of horizontal side length $N^{-1}$
and thickness $HN^{-2}$, where $H>0$ is fixed. More precisely, our
bound for the fourth moment involves the entropy of the normalized
squared $L_4$ norms of the functions. We first establish a weighted estimate for rectangles
in the plane. To deal with functions whose Fourier transforms are
supported in caps, we associate a reflection with each common difference
of frequencies. The cancellation between two such reflections gives
the required estimate for the second derivatives of the fourth moment
with respect to the coefficients.
\end{abstract}
\AddToHookNext{cmd/@settitle/before}{\global\topskip=12pt\relax}
\maketitle

\section{Introduction and main results}\label{s:intro}

The purpose of this paper is to determine the optimal order of the
decoupling constant for the paraboloid in $\R^3$ at the critical
exponent $4$. We start by recalling the decoupling inequality in
this case. Let
\[
 \mathbb P^2=\{(\xi,|\xi|^2):\xi\in[0,1]^2\}\subset\R^3.
\]
Throughout this paper $N$ is a positive integer and $H$ is a fixed
positive number. Denote by $\B_N$ the set $\{0,1,\ldots,N-1\}^2$.
For each $b\in\B_N$ we consider the closed cap
\Be\label{e:cap}
 \Theta_{N,H}(b)=\big\{(\xi,\tau)\in\R^2\times\R:
   N\xi\in b+[0,1]^2,\quad \big|\tau-|\xi|^2\big|\le HN^{-2}\big\}.
\Ee
We use the convention $\wh f(z)=\int_{\R^3}f(X)e^{-2\pi i X\cdot z}\dd X$
for the Fourier transform. For $f\in L_4(\R^3)$ the Fourier transform
is understood in the sense of tempered distributions.

Let $D_\square(N,H)$ be the least nonnegative constant for which
\Be\label{e:dec}
 \left\|\sum_{b\in\B_N} f_b\right\|_{L_4(\R^3)}
 \le D_\square(N,H)
       \left(\sum_{b\in\B_N}\|f_b\|_{L_4(\R^3)}^2\right)^{1/2}
\Ee
holds for all complex-valued functions $f_b\in L_4(\R^3)$ satisfying
$\supp\wh f_b\subset\Theta_{N,H}(b)$. We do not impose any condition
relating the functions on different caps. In particular, the caps in
\eqref{e:cap} may have common boundary points.

In their work on the $\ell^2$ decoupling conjecture, J.~Bourgain and
C.~Demeter \cite[Theorem~1.1]{BD} established the decoupling inequality
for compact $C^2$ hypersurfaces with positive definite second fundamental
form. At thickness $\delta$, the power of $\delta$ in their estimate
for $p\ge 2(n+1)/(n-1)$ is
\[
             -\frac{n-1}{4}+\frac{n+1}{2p}-\eps,
             \qquad \eps>0.
\]
Taking $n=3$, $p=4$ and $\delta=N^{-2}$, we see that the first two
terms cancel. Thus the loss allowed by the decoupling theorem at this
exponent is $O_\eps(N^\eps)$, upon changing $\eps$. It is natural
to ask how small a loss one can have in \eqref{e:dec}.

Consider the exponential sum
\[
 S_N(x,t)=\sum_{b\in\B_N}e^{2\pi i(b\cdot x+|b|^2t)},\qquad
 (x,t)\in\T^2\times\T,
\]
where $\T=\R/\Z$ is equipped with normalized Haar measure.
By orthogonality we have
\[
 \int_{\T^2\times\T}|S_N(x,t)|^4\dd x\dd t=\mathcal N_N,
\]
where $\mathcal N_N$ denotes the number of ordered quadruples
$(b_1,b_2,b_3,b_4)\in\B_N^4$ satisfying
\[
 b_1+b_4=b_2+b_3,\qquad |b_1|^2+|b_4|^2=|b_2|^2+|b_3|^2.
\]
By the quadratic structure of the paraboloid, these quadruples
correspond precisely to rectangles in the plane, including degenerate
ones. The lower bound
\[
                    \mathcal N_N\gtrsim N^4(1+\log N)
\]
is familiar from the periodic restriction problem of J.~Bourgain
\cite{Bou}. See N.~Kishimoto \cite[Lemma~2.1 and Section~3]{Kis}
and S.~Herr and B.~Kwak \cite[(1.1)]{HK}. For completeness we give
a proof in Lemma~\ref{l:grid}.

Our first result determines the optimal order of the constant
in \eqref{e:dec}.

\begin{theorem}\label{t:grid}
Suppose that $H>0$ is fixed. Then for every integer $N\ge1$ we have
\Be\label{e:main}
               D_\square(N,H)\asymp_H(1+\log N)^{1/4}.
\Ee
The constant in the lower estimate can be taken independent of $H$.
\end{theorem}

We write $A_1\lc A_2$ or $A_2\gtrsim A_1$ if $A_1\le C A_2$ for
some absolute constant $C$. We write $A_1\asymp A_2$ if both
$A_1\lc A_2$ and $A_2\lc A_1$ hold. Dependence on a parameter is
indicated by a subscript. For simplicity we write $\|f\|_p$ for
$\|f\|_{L_p(\R^3)}$ when there is no ambiguity.

It should be pointed out that the norm on the right hand side of
\eqref{e:dec} is the $\ell^2$ sum of the $L_4$ norms. In fact,
by the triangle inequality in $L_2(\R^3)$,
\[
 \left\|\left(\sum_b|f_b|^2\right)^{1/2}\right\|_4^2
       =\left\|\sum_b|f_b|^2\right\|_2
       \le\sum_b\|f_b\|_4^2 .
\]
Using the expression on the left would give a stronger inequality.
For square function estimates for elliptic quadrics at the exponent
$2n/(n-1)$, which is $3$ in dimension three, see F.~Temur
\cite[(1.4)]{Tem}.

In order to state our second result, we make the change of frequency
variables $(\xi,\tau)\mapsto(N\xi,N^2\tau)$. In these coordinates it
is convenient to allow the centers of the caps to be arbitrary points
of the plane. For $A\ge1$ and $b\in\R^2$ set
\[
 \CC_A(b)=\big\{(\xi,\tau):|\xi-b|\le A/2,\quad
                               \big|\tau-|\xi|^2\big|\le A/2\big\}.
\]
Here $|\cdot|$ denotes the Euclidean norm. Let $I$ be a nonempty
finite index set. We assume that the family $\{b_i\}_{i\in I}$ satisfies
\Be\label{e:pack}
        \#\{i\in I:|b_i-y|\le64A\}\le M,\qquad y\in\R^2.
\Ee
Notice that we count indices in \eqref{e:pack}. In particular, two
centers are allowed to coincide. If every closed unit disc contains
at most $K$ centers counted with multiplicity, then \eqref{e:pack}
holds with $M=(512A+2)^2K$. Indeed, a disc of radius $64A$ meets at
most $(512A+2)^2$ squares of the grid of mesh $1/4$, and each such
square is contained in a unit disc.

For a family of functions
$\{f_i\}_{i\in I}$ with $\mu=\sum_i\|f_i\|_4^2>0$, write
\[
         q_i=\frac{\|f_i\|_4^2}{\mu},\qquad
         \HH(q)=\sum_{i:q_i>0}q_i\log\frac1{q_i}.
\]
Thus $\HH(q)$ is the Shannon entropy of the probability $q$.
All logarithms are natural.

\begin{theorem}\label{t:entropy}
Let $A,M\ge1$ and let $\{b_i\}_{i\in I}$ satisfy \eqref{e:pack}.
Suppose that $f_i\in L_4(\R^3)$ and $\supp\wh f_i\subset\CC_A(b_i)$
for each $i\in I$. Then
\Be\label{e:entropy}
 \left\|\sum_{i\in I}f_i\right\|_4^4
    \le 2080 A^2 M^2 \big(1+\HH(q)\big)
                       \left(\sum_{i\in I}\|f_i\|_4^2\right)^2 .
\Ee
When $\mu=0$, the right hand side is taken to be zero.
\end{theorem}

Observe that the diameter of the set of centers does not occur in
\eqref{e:entropy}. If $m$ of the functions are nonzero, then Jensen's
inequality gives
\[
       \HH(q)\le\log\left(\sum_{q_i>0}q_i\,\frac1{q_i}\right)=\log m .
\]
On the grid in \eqref{e:cap}, $\HH(q)\le 2\log N$. Applying
Theorem~\ref{t:entropy} after dilation therefore gives the upper
bound in Theorem~\ref{t:grid} (see Section~\ref{s:grid}).
To see how much more precise Theorem~\ref{t:entropy} can be, consider
a family with most of its mass on one cap. For $m\ge3$ put
\[
 q_1=1-\rho,\qquad q_2=\cdots=q_m=\frac{\rho}{m-1},
       \qquad \rho=\frac1{\log m}.
\]
Then $0<\rho<1$ and
\[
 \begin{aligned}
 \HH(q)
    &=(1-\rho)\log\frac1{1-\rho}
        +\rho\log\frac1{\rho}+\rho\log(m-1)\\
    &\le\log2+1.
 \end{aligned}
\]
Thus \eqref{e:entropy} gives
\[
 \left\|\sum_i f_i\right\|_4
      \lc_{A,M}\left(\sum_i\|f_i\|_4^2\right)^{1/2}
\]
with a constant independent of $m$, even when $m=N^2$.

Denote by $D_\circ(N,A)$ the least constant in \eqref{e:dec} with
the caps replaced by $\CC_A(b)$, $b\in\B_N$. To make the dependence
of our estimates clear, we shall prove that, for $A\ge1$,
\Be\label{e:explicit}
 \frac{1+\log N}{300000}\le D_\circ(N,A)^4
              \le 2080 A^2(128A+2)^4(1+2\log N).
\Ee
The same estimates hold for $D_\square(N,H)^4$ upon taking
$A=\max\{4,2H\}$. We make no attempt to optimize the numerical
constants.

\subsection{Outline of the proof}
We now describe the main ideas in the proof of Theorem~\ref{t:entropy}.
Write $f_i=\sqrt{\mu q_i}\,g_i$, where $\|g_i\|_4\le1$. Keeping the
functions $g_i$ fixed, we regard
\[
                F(q)=\left\|\sum_i\sqrt{q_i}\,g_i\right\|_4^4
\]
as a function of $q$. Let $c=\sum_i q_i b_i$ and $x_i=b_i-c$.
We vary $q$ along the two lines $q_i(1+s x_{i,\nu})$, $\nu=1,2$.
The sum of the two second derivatives of the entropy at $s=0$ is
$-\sum_iq_i|x_i|^2$. This suggests estimating the second derivatives
of $F$ from below and applying the second derivative test at a maximum
of $F-B\HH$ for a suitable $B$. We explain in Section~\ref{s:var}
how to carry this out even when some $q_i$ vanish.

The reason for choosing these two variations can be seen from an
exact rectangle. If $h$ and $v$ are its two nonzero adjacent sides
and $S_h,S_v$ are the reflections in the lines $\R h,\R v$, then
$S_h+S_v=0$. In the second derivative of the weighted sum over
rectangles we can separate a sum of squares, leaving a sum involving
$S_h$. Interchanging the two sides gives the same sum with $S_v$
in place of $S_h$. The two sums cancel.

There is a difficulty in applying this argument to functions supported
in frequency in the caps $\CC_A(b_i)$. Indeed, a term in the expansion
of $F$ has the form
\[
           \int_{\R^3}g_i\overline{g_j}\,\overline{g_k}g_l .
\]
Suppose that $|b_i-b_j|=D$ is large and $|b_i-b_k|\le D$.
For fixed $i,j$ the possible centers $b_k$ lie in a strip of length
$O(D)$ and bounded width, with constants depending on $A$.
To compensate for the number of choices of $k$, we seek an error of
order $D^{-1}$ when both sides are long. If we use only the differences
of the centers, the error in the angle can be of order $|b_i-b_k|^{-1}$,
which may be much larger.

To overcome this difficulty, we apply Plancherel's theorem to
$g_i\overline{g_j}$ and $g_k\overline{g_l}$. Wherever both Fourier
transforms are nonzero, the same frequency can be written as a
difference in two ways. We use the horizontal component of this
frequency to define the reflection. Writing $d=b_i-b_j$, we compare the
reflection for the first pairing with $S_d$ and the one obtained
after interchanging $j$ and $k$ with $-S_d$. The principal terms cancel by the symmetry of
the above integral. The remaining terms have the desired decay, as
we shall see in Lemma~\ref{l:long}.

\subsection{Related results}
For a set of $m$ points in the plane the upper bound $O(m^2\log(2m))$
for the number of nondegenerate rectangles follows from the repeated angle estimate
of J.~Pach and M.~Sharir \cite{PS}, since three vertices determine
the fourth one. For $m$ points on the paraboloid in $\R^3$,
C.~Demeter \cite[Theorem~2.5]{Dem} obtained a discrete restriction
estimate with loss $O_\eps(m^\eps)$ in the normalized $L_4$ norm on
balls of sufficiently large radius, depending on the configuration.

For weighted counts, M.~Wang and Y.~Xiong \cite[Lemma~3.3, (3.13)]{WX}
proved an estimate for nondegenerate parallelograms whose adjacent
directions belong to a matching of directions. Pairing each direction
with its perpendicular and taking the weights to be $\sqrt{q_i}$,
one obtains an upper bound $C\log(2+m)$ for the weighted sum over
nondegenerate rectangles. In Theorem~\ref{t:rect} we obtain the bound
$2\HH(q)+\sum_i q_i^2$ for rectangles, including the degenerate ones.
For estimates on the number of approximate rectangles under separation
and nonconcentration assumptions, we refer to C.~Demeter and
W.~O'Regan \cite[(1.3), (1.4) and Theorem~1.5]{DO}. In the case of
caps we shall keep the coefficients of the fourfold integrals in the
sum until we have used their symmetry.

The paper is organized as follows. In Section~\ref{s:var} we prove
a comparison lemma and apply it to rectangles in the plane.
Section~\ref{s:gram} is devoted to an estimate for a finite Gram matrix.
In Section~\ref{s:fourier} we apply this estimate to prove
Theorem~\ref{t:entropy}. Finally, in Section~\ref{s:grid} we prove
Theorem~\ref{t:grid} by a dilation argument and a counting estimate.

\section{A comparison lemma and rectangles in the plane}\label{s:var}

In this section we first give a criterion for estimating a function
on the probability simplex by the entropy. We then apply this criterion
to a weighted sum over rectangles. This special case will also explain
the use of reflections in the next section.

\subsection{A comparison lemma}\label{ss:comparison}
Let $I$ be a nonempty finite index set and let $b_i\in\R^2$ for
$i\in I$. In the application to Theorem~\ref{t:grid} we shall take
$I=\B_N$ and $b_i=i$. Here the points $b_i$ need not be lattice
points. Denote by
\[
             \Delta_I=\left\{q\in[0,1]^I:\sum_{i\in I}q_i=1\right\}
\]
the probability simplex. For each $q\in\Delta_I$ put
\[
 \begin{gathered}
 c=\sum_i q_i b_i,\qquad x_i=b_i-c=(x_{i,1},x_{i,2}),\\
 V=\sum_iq_i|x_i|^2,\qquad V_2=\sum_iq_i^2|x_i|^2,\qquad
 P_2(q)=\sum_iq_i^2 .
 \end{gathered}
\]
For $\nu=1,2$ consider the line
\Be\label{e:line}
            q^{(\nu)}_i(s)=q_i(1+s x_{i,\nu}),\qquad i\in I.
\Ee
Since $\sum_iq_ix_i=0$, we have $\sum_iq^{(\nu)}_i(s)=1$.
Moreover, for $|s|$ sufficiently small, $1+s x_{i,\nu}>0$ for
all $i$. Thus $q^{(\nu)}(s)$ has the same support as $q$ and stays
in the same face of $\Delta_I$ for both signs of $s$. We shall use the notation
\[
       \DD F(q)=\sum_{\nu=1}^2
          \left.\frac{\dd^2}{\dd s^2}F(q^{(\nu)}(s))\right|_{s=0}.
\]
In taking these derivatives the vectors $x_i$ are fixed at their
values at $q$.

Recall that $( -u\log u)''=-1/u$ for $u>0$. For $q_i>0$, the
contribution of the $i$th term of the entropy to the derivative
of order two in \eqref{e:line} is $-(q_i x_{i,\nu})^2/q_i$.
When $q_i=0$ the term vanishes identically. In the same way the
corresponding derivative of $(q_i^{(\nu)}(s))^2$ is $2q_i^2 x_{i,\nu}^2$.
Summing over $i$ and $\nu$ gives
\Be\label{e:traces}
                  \DD\HH(q)=-V,\qquad \DD P_2(q)=2V_2 .
\Ee

\begin{lemma}\label{l:max}
Let $F$ be a real continuous function on $\Delta_I$ which is twice
differentiable along the lines \eqref{e:line} at each $q\in\Delta_I$.
Suppose that $B\ge0$ and $C\in\R$ satisfy
\[
 F(q)\le C\quad\text{if }V_2=0,\qquad
 \DD F(q)\ge-BV\quad\text{if }F(q)>C .
\]
Then $F(q)\le C+B\HH(q)$ for all $q\in\Delta_I$.
In particular, if $U,W\ge0$ and
\Be\label{e:suff}
        F(q)\le U+WV,\qquad \DD F(q)\ge-(U+WV)
                  \quad(q\in\Delta_I),
\Ee
then $F(q)\le 2U+2W\HH(q)$.
\end{lemma}

\begin{proof}
We wish to show that $F-B\HH\le C$ on $\Delta_I$. By
\eqref{e:traces} and the second hypothesis of the lemma,
$\DD(F-B\HH)\ge0$ wherever $F>C$. To obtain a strict inequality
at a possible maximum above $C$, we introduce the auxiliary function
\[
       G_\eps(q)=F(q)-B\HH(q)+\eps\big(P_2(q)-1\big),
                    \qquad \eps>0 .
\]
Since $P_2(q)\le\sum_i q_i=1$ and $\HH(q)\ge0$, we have
$G_\eps(q)\le F(q)$. It suffices to prove that
$\max_{\Delta_I}G_\eps\le C$ for every $\eps>0$.

Fix $\eps>0$. The simplex $\Delta_I$ is compact and $G_\eps$ is
continuous on $\Delta_I$, since $u\log u\to0$ as $u\downarrow0$.
Hence there is a $q^*\in\Delta_I$ such that
$G_\eps(q^*)=\max_{\Delta_I}G_\eps$. Suppose to the contrary that
$G_\eps(q^*)>C$. Then $F(q^*)>C$. The first hypothesis implies
$V_2(q^*)>0$, and the second one, together with \eqref{e:traces},
gives
\[
 \DD G_\eps(q^*)=\DD F(q^*)+BV(q^*)+2\eps V_2(q^*)
                  \ge 2\eps V_2(q^*)>0 .
\]

We now restrict $G_\eps$ to each of the two lines through $q^*$.
Let $x_i^*=b_i-\sum_jq_j^*b_j$ and, for $\nu=1,2$, set
\[
  g_\nu(s)=G_\eps\big((q_i^*(1+s x_{i,\nu}^*))_{i\in I}\big).
\]
By the observation following \eqref{e:line}, the argument of
$G_\eps$ belongs to $\Delta_I$ for all sufficiently small $|s|$,
even if $q^*$ is on the boundary. Thus $g_\nu(s)\le g_\nu(0)$
on an open interval about zero. By assumption on $F$ and the
calculation in \eqref{e:traces}, $g_\nu$ is twice differentiable
at zero. The necessary condition for a maximum of a function of one
variable gives $g_\nu''(0)\le0$. Consequently
\[
            \DD G_\eps(q^*)=g_1''(0)+g_2''(0)\le0,
\]
a contradiction. It follows that $G_\eps(q)\le G_\eps(q^*)\le C$
for every $q\in\Delta_I$. Letting $\eps\downarrow0$ gives
$F(q)\le C+B\HH(q)$.

To see the last assertion, notice that $V_2=0$ implies $x_i=0$
whenever $q_i>0$, and hence $V=0$. In this case $F\le U$.
If $F>2U$, the first inequality in \eqref{e:suff} yields $U<WV$.
It follows from the second one that $\DD F\ge-2WV$. Applying the
first assertion with $C=2U$ and $B=2W$ completes the proof.
\end{proof}

We next compute the derivative which will occur in the expansion
of the fourth moment. For $i,j,k,l\in I$ let
\[
    w_{ijkl}=(q_iq_jq_kq_l)^{1/2},\qquad
    \delta_{ijkl}=b_i-b_j-b_k+b_l .
\]
We claim that
\Be\label{e:weight}
 \DD w_{ijkl}
   =w_{ijkl}\left(x_i\cdot x_l+x_j\cdot x_k
                         -\frac14|\delta_{ijkl}|^2\right).
\Ee
To prove \eqref{e:weight}, fix $\nu\in\{1,2\}$ and write, for
this calculation only,
\[
       a=x_{i,\nu},\qquad b=x_{j,\nu},\qquad
       c=x_{k,\nu},\qquad d=x_{l,\nu}.
\]
Along the line \eqref{e:line} we have
\[
 w_{ijkl}(q^{(\nu)}(s))=w_{ijkl}(q)\,g(s),\qquad
 g(s)=\sqrt{(1+sa)(1+sb)(1+sc)(1+sd)} .
\]
We first group the factors corresponding to the pairs $(i,l)$
and $(j,k)$ by setting
\[
       u(s)=(1+sa)(1+sd),\qquad v(s)=(1+sb)(1+sc).
\]
This choice of pairs will give the two scalar products in
\eqref{e:weight}. To isolate the remaining term, put
$r(s)=\sqrt{u(s)}-\sqrt{v(s)}$. Then
\[
  g(s)=\sqrt{u(s)v(s)}
      =\frac{u(s)+v(s)}2-\frac12 r(s)^2 .
\]
The second derivative of the first term at zero is $ad+bc$.
Since $u(0)=v(0)=1$, we have $r(0)=0$ and
\[
 r'(0)=\tfrac12\big(u'(0)-v'(0)\big)=\tfrac12(a+d-b-c).
\]
It follows that
\[
 \left.\frac{\dd^2}{\dd s^2}\frac{r(s)^2}{2}\right|_{s=0}
   =r'(0)^2+r(0)r''(0)=\frac14(a+d-b-c)^2 .
\]
Thus $g''(0)=ad+bc-\frac14(a+d-b-c)^2$. Summing the two
directional derivatives gives
\[
 \DD w_{ijkl}=w_{ijkl}\left(x_i\cdot x_l+x_j\cdot x_k
                 -\frac14|x_i+x_l-x_j-x_k|^2\right).
\]
The common translation cancels in
$x_i+x_l-x_j-x_k=b_i+b_l-b_j-b_k=\delta_{ijkl}$, which proves
\eqref{e:weight}. This computation also applies to repeated indices.
If any of the four masses vanishes, the weight is identically zero
on both lines.

\subsection{Reflections in the plane}
For $h=(h_1,h_2)\ne0$ put $h^\perp=(-h_2,h_1)$ and
$n_h=h^\perp/|h|$. Denote by $S_h$ the reflection in the line
$\R h$. Writing $y=y_\parallel+y_\perp$, where
$y_\perp=(n_h\cdot y)n_h$ and $y_\parallel\in\R h$, we have
\Be\label{e:reflect}
 S_h y=(\mathrm{Id}-2n_h n_h^{\mathsf T})y
      =y-2(n_h\cdot y)n_h=y_\parallel-y_\perp .
\Ee
For convenience we put $n_0=0$ and $S_0=\mathrm{Id}$. In particular,
$|S_hy|=|y|$ for all $h,y\in\R^2$.

\begin{figure}[htb]
\centering
\begin{minipage}[t]{.485\linewidth}
\centering
\begin{tikzpicture}[x=1cm,y=1cm,>=Stealth,font=\small]
 \path[use as bounding box] (-.82,-.64) rectangle (4.64,3.64);
 \draw[black!55,densely dashed] (0,0)--(3.87,0) node[right,black] {$\R$};
 \draw[black!65] (1.56,0) arc[start angle=0,end angle=38,radius=1.56];
 \node at (23:1.86) {$\theta$};
 \begin{scope}[rotate=38]
  \coordinate (O) at (0,0);
  \coordinate (P) at (3,0);
  \coordinate (Y) at (3,1.5);
  \coordinate (H) at (3,-1.5);
  \draw[black!60] (-.54,0)--(4.15,0) node[right,black] {$\R h$};
  \draw[black!65] (2.80,0)--(2.80,.20)--(3,.20);
  \draw[black!70,->] (O)--(P) node[pos=.57,above left=1pt,black]
                                            {$y_\parallel$};
  \draw[black!70,->] (P)--(Y) node[midway,above right=1pt,black]
                                            {$y_\perp$};
  \draw[black!70,->] (P)--(H) node[midway,above right=1pt,black]
                                            {$-y_\perp$};
  \draw[thick,->] (O)--(Y) node[above] {$y$};
  \draw[thick,->] (O)--(H) node[right] {$S_h y$};
  \draw[thin] (-26.565:.71) arc[start angle=-26.565,end angle=0,radius=.71];
  \draw[thin] (0:.71) arc[start angle=0,end angle=26.565,radius=.71];
  \draw (13.2825:.64)--(13.2825:.78)
        (-13.2825:.64)--(-13.2825:.78);
  \fill (O) circle(1.1pt) node[below=1pt] {$0$};
 \end{scope}
\end{tikzpicture}
\caption{The reflection $S_h$ reverses the sign of $y_\perp$.}
\label{fig:reflection}
\end{minipage}\hfill
\begin{minipage}[t]{.485\linewidth}
\centering
\begin{tikzpicture}[x=1cm,y=1cm,>=Stealth,font=\small]
 \path[use as bounding box] (-3.05,-2.14) rectangle (3.05,2.14);
 \draw[black!60] (-2.6,0)--(2.6,0) node[above left,black] {$\R h$};
 \draw[black!60] (0,-1.83)--(0,1.85) node[below right,black] {$\R v$};
 \draw[black!60] (-.19,0)--(-.19,-.19)--(0,-.19);
 \draw[densely dashed,black!55] (-1.84,1.25)--(1.84,1.25)--(1.84,-1.25);
 \draw[thick,->] (0,0)--(1.84,1.25) node[above] {$y$};
 \draw[thick,->] (0,0)--(-1.84,1.25) node[above] {$S_v y$};
 \draw[thick,->] (0,0)--(1.84,-1.25) node[below] {$S_h y$};
 \fill (0,0) circle(1.1pt) node[below left=4pt] {$0$};
\end{tikzpicture}
\caption{For perpendicular axes, $S_vy=-S_hy$.}
\label{fig:opposite}
\end{minipage}
\end{figure}

Identify $\R^2$ with $\C$ and write $h=|h|e^{\mathrm{i}\theta}\ne0$.
To compute the reflection in Figure~\ref{fig:reflection}, rotate
$\R h$ to the real axis, conjugate and rotate back. This gives
\[
 S_hy=e^{\mathrm{i}\theta}\overline{e^{-\mathrm{i}\theta}y}
     =e^{2\mathrm{i}\theta}\overline y
     =\frac{h^2}{|h|^2}\overline y .
\]
In other words, conjugation changes the angle $\varphi$ of a
nonzero $y$ to $-\varphi$, and multiplication by $e^{2\mathrm{i}\theta}$
changes it to $2\theta-\varphi$. Only the multiplier depends on
the axis. For $v\ne0$ perpendicular to $h$, the angle of the axis
changes by $\pi/2$ modulo $\pi$, so the multiplier changes sign.
Hence $S_h+S_v=0$. Geometrically, the two components of $y$
interchange their roles, giving
$S_vy=y_\perp-y_\parallel=-S_hy$ as in Figure~\ref{fig:opposite}.

We shall need a quantitative version of this cancellation when the
two directions are nearly perpendicular. For $z,w\in\R^2$ write
\[
 z*w=(z_1w_1-z_2w_2,\,z_1w_2+z_2w_1).
\]
This is the vector corresponding to the product of $z$ and $w$
under the usual identification of $\R^2$ with $\C$.

\begin{lemma}\label{l:refl}
Let $h,v\in\R^2\setminus\{0\}$ and $x,y\in\R^2$. Then
\[
 |h|^2|v|^2\,x\cdot(S_h+S_v)y=2(h\cdot v)\,(h*v)\cdot(x*y).
\]
Consequently,
\begin{align}
 |x\cdot(S_h+S_v)y|
       &\le \frac{2|h\cdot v|}{|h||v|}|x||y|,\label{e:plus}\\
 |x\cdot(S_h-S_v)y|
       &\le \frac{2|h-v|}{|v|}|x||y|.\label{e:minus}
\end{align}
\end{lemma}

\begin{proof}
Recall that for $x,y\in\C$ the Euclidean inner product is
\[
    x\cdot y=x_1y_1+x_2y_2
      =\operatorname{Re}(x\overline y)
      =\operatorname{Re}(\overline x y).
\]
By the formula for $S_hy$ below Figure~\ref{fig:reflection}, both
reflections act on the same $\overline y$. Adding their coefficients
and clearing the denominators, we find that
\[
 h^2|v|^2+v^2|h|^2=hv(h\overline v+v\overline h)=2(h\cdot v)hv .
\]
It follows that
\begin{align*}
 |h|^2|v|^2\,x\cdot(S_h+S_v)y
   &=\operatorname{Re}\big((h^2|v|^2+v^2|h|^2)\overline{xy}\big)\\
   &=2(h\cdot v)\operatorname{Re}\big(hv\,\overline{xy}\big)\\
   &=2(h\cdot v)\,(h*v)\cdot(x*y).
\end{align*}
By the Cauchy--Schwarz inequality and the multiplicativity of the
complex modulus,
\[
       |(h*v)\cdot(x*y)|\le |h*v|\,|x*y|=|h||v||x||y|.
\]
Substituting this in the identity proves \eqref{e:plus}.

Finally, since $S_{v^\perp}=-S_v$, we may apply \eqref{e:plus}
to $h$ and $v^\perp$. Using $h\cdot h^\perp=0$, we have
\[
 |h\cdot v^\perp|=|h\cdot(v^\perp-h^\perp)|
                 =|h\cdot(v-h)^\perp|\le |h||v-h|.
\]
It follows that
\[
 |x\cdot(S_h-S_v)y|
 \le\frac{2|h\cdot v^\perp|}{|h||v^\perp|}|x||y|
 \le\frac{2|h-v|}{|v|}|x||y| .\qedhere
\]
\end{proof}

\subsection{A weighted estimate for rectangles}
Theorem~\ref{t:rect} below serves as a model for the estimate in
Section~\ref{s:gram}. Here the frequencies are points on the
paraboloid. The equality of two differences of frequencies gives
an exact rectangle in the plane, so that the two reflections in
Lemma~\ref{l:refl} cancel whenever both sides are nonzero.

For $b_i\in\R^2$ put $\lift b_i=(b_i,|b_i|^2)$. Denote by $\RR$
the set of all ordered quadruples $(i,j,k,l)\in I^4$ satisfying
\Be\label{e:exact}
              \lift b_i-\lift b_j=\lift b_k-\lift b_l .
\Ee
We first explain the role of the quadratic function $b\mapsto|b|^2$
in \eqref{e:exact}. The horizontal coordinates give
\[
        h=b_i-b_j=b_k-b_l,\qquad v=b_i-b_k=b_j-b_l .
\]
Thus $b_i,b_j,b_l,b_k$, taken in this order, form a parallelogram.
Recall from Section~\ref{ss:comparison} that $x_i=b_i-c$ with
the same $c$ for all $i$. Hence we also have
\[
        h=x_i-x_j=x_k-x_l,\qquad v=x_i-x_k=x_j-x_l .
\]
By the polarization identity $|a|^2-|b|^2=(a+b)\cdot(a-b)$,
\[
       |b_i|^2-|b_j|^2=(b_i+b_j)\cdot h,\qquad
       |b_k|^2-|b_l|^2=(b_k+b_l)\cdot h .
\]
Subtracting these equalities gives
\[
 |b_i|^2-|b_j|^2-|b_k|^2+|b_l|^2
       =\big((b_i-b_k)+(b_j-b_l)\big)\cdot h=2v\cdot h .
\]
Thus, under the horizontal relation, the last coordinate of
\eqref{e:exact} is equivalent to $h\cdot v=0$. This proves the
claimed correspondence in both directions, allowing either or both
sides to have length zero.

For a probability $q$ on $I$ define the weighted sum
\[
       \EE_b(q)=\sum_{(i,j,k,l)\in\RR} w_{ijkl}
               =\sum_{(i,j,k,l)\in\RR}\sqrt{q_iq_jq_kq_l}.
\]
The distinctness assumption below concerns the points of the
indexed family, that is, $b_i=b_j$ if and only if $i=j$.
The four indices of a member of $\RR$ need not be distinct.
In particular, the quadruples $(i,i,k,k)$ with $h=0$ and
$(i,j,i,j)$ with $v=0$ are included. Their common case $(i,i,i,i)$
is counted only once.

\begin{theorem}\label{t:rect}
Suppose that the points $b_i$, $i\in I$, are distinct. Then for
any probability $q$ on $I$,
\Be\label{e:rect}
                   \EE_b(q)\le 2\HH(q)+P_2(q).
\Ee
In particular the number of ordered rectangles, including degenerate
ones, determined by $m$ distinct points in the plane is at most
$2m^2\log m+m$.
\end{theorem}

\begin{proof}
We apply Lemma~\ref{l:max} to $F=\EE_b-P_2$ with $C=0$ and $B=2$.
The function $F$ is continuous on $\Delta_I$ and twice differentiable
along \eqref{e:line} by the calculation of \eqref{e:weight}.
If $V_2=0$, then $b_i=c$ whenever $q_i>0$. By distinctness only one
index has positive mass. Thus $\EE_b(q)=P_2(q)=1$ and $F(q)=0$.
It remains to prove that $\DD F\ge-2V$. We shall prove this
inequality for every $q\in\Delta_I$.

For $(i,j,k,l)\in\RR$ we have $\delta_{ijkl}=0$ and
$x_i+x_l=x_j+x_k$. Moreover,
\begin{align*}
 |x_i|^2+|x_l|^2-|x_j|^2-|x_k|^2
   &=|b_i|^2+|b_l|^2-|b_j|^2-|b_k|^2-2c\cdot\delta_{ijkl}\\
   &=0
\end{align*}
by \eqref{e:exact}. Expanding $|x_i+x_l|^2=|x_j+x_k|^2$ therefore
gives $x_i\cdot x_l=x_j\cdot x_k$. It follows from \eqref{e:weight}
that
\Be\label{e:drect}
             \frac12\DD\EE_b=\sum_{\RR}w_{ijkl}\,x_i\cdot x_l .
\Ee
When $h=0$, we have $i=j$ and $k=l$. The contribution of these
terms to \eqref{e:drect} vanishes, since
\[
    \sum_{i,k}q_iq_k\,x_i\cdot x_k
       =\left|\sum_i q_i x_i\right|^2=0.
\]

For $h\ne0$, we use \eqref{e:reflect} to write
\[
       x_i\cdot x_l=x_i\cdot S_hx_l+2(n_h\cdot x_i)(n_h\cdot x_l).
\]
We first show that the second term gives a sum of squares.
Fix a lifted difference $\eta=(h,\tau)$ with $h\ne0$ and put
\[
             P_\eta=\{(i,j)\in I^2:\lift b_i-\lift b_j=\eta\}.
\]
For $(k,l)\in P_\eta$ we have $x_k-x_l=h$, so
$n_h\cdot x_l=n_h\cdot x_k$. Once $\eta$ is fixed, the two
pairs range independently over the same set $P_\eta$. Hence
\begin{align*}
 &\sum_{(i,j)\in P_\eta}\sum_{(k,l)\in P_\eta}
       w_{ijkl}(n_h\cdot x_i)(n_h\cdot x_l)\\
 &\quad=\left(\sum_{(i,j)\in P_\eta}\sqrt{q_iq_j}\,n_h\cdot x_i\right)
        \left(\sum_{(k,l)\in P_\eta}\sqrt{q_kq_l}\,n_h\cdot x_k\right)\\
 &\quad=\left(\sum_{(i,j)\in P_\eta}\sqrt{q_iq_j}\,n_h\cdot x_i\right)^2 .
\end{align*}
Summing over all distinct lifted differences with $h\ne0$, we get
\Be\label{e:rectsq}
 \frac12\DD\EE_b
   =\sum_{\RR,\,h\ne0}w_{ijkl}\,x_i\cdot S_hx_l
    +2\sum_{\eta=(h,\tau),\,h\ne0}
         \left(\sum_{(i,j)\in P_\eta}\sqrt{q_iq_j}\,n_h\cdot x_i\right)^2 .
\Ee

We now turn to the first sum in \eqref{e:rectsq}. Consider first
the terms with $v\ne0$. Writing \eqref{e:exact} in the form
$\lift b_i+\lift b_l=\lift b_j+\lift b_k$, we see that interchanging
$j$ and $k$ preserves $\RR$ and $w_{ijkl}$, and interchanges $h$
and $v$. Averaging the two expressions for this sum gives
\[
 \sum_{\RR,\,h\ne0,\,v\ne0} w_{ijkl}\,x_i\cdot S_hx_l
   =\frac12\sum_{\RR,\,h\ne0,\,v\ne0}
        w_{ijkl}\,x_i\cdot(S_h+S_v)x_l=0,
\]
since $h\perp v$ and both vectors are nonzero.

It remains to consider $h\ne0$ and $v=0$. In this case $i=k$,
$j=l$ and $i\ne j$. Since $S_h$ is an isometry,
\[
 x_i\cdot S_hx_j\ge-|x_i||S_hx_j|
                 =-|x_i||x_j|\ge-\tfrac12(|x_i|^2+|x_j|^2).
\]
Discarding the nonnegative squares in \eqref{e:rectsq} now yields
\begin{align*}
 \frac12\DD\EE_b
    &\ge\sum_{i\ne j}q_iq_j\,x_i\cdot S_{b_i-b_j}x_j\\
    &\ge-\frac12\sum_{i\ne j}q_iq_j(|x_i|^2+|x_j|^2)\\
    &=-\sum_i q_i|x_i|^2\sum_{j\ne i}q_j
     =-\sum_i q_i(1-q_i)|x_i|^2=-V+V_2 .
\end{align*}
By \eqref{e:traces}, $\DD P_2=2V_2$. Thus
$\DD(\EE_b-P_2)\ge-2V$, and Lemma~\ref{l:max} proves \eqref{e:rect}.

Finally, suppose that $\#I=m$ and take the uniform probability
$q_i=1/m$. Then $w_{ijkl}=m^{-2}$ for every quadruple,
$\HH(q)=\log m$ and $P_2(q)=1/m$. Substituting in \eqref{e:rect}
gives
\[
          \frac{\#\RR}{m^2}=\EE_b(q)\le 2\log m+\frac1m.
\]
Multiplying by $m^2$ gives $\#\RR\le 2m^2\log m+m$.
\end{proof}

Notice that the square in \eqref{e:rectsq} was formed for a fixed
difference $\eta$ before we interchanged the indices $j$ and $k$.
For functions with Fourier supports in caps, the same order of
summation will be important.

\section{An estimate for Gram matrices}\label{s:gram}

We first formulate a finite version of the estimate needed in the
proof of Theorem~\ref{t:entropy}. We continue to use the notation of
Section~\ref{s:var}. The centers $b_i$ need no longer be distinct.

Let $\mathcal A$ be a finite set. For each $\alpha\in\mathcal A$
let $h_\alpha\in\R^2$ and let $a_{\alpha,ij}$, $i,j\in I$, be real
numbers. We consider the Gram matrix with entries
\[
               G_{ijkl}=\sum_{\alpha\in\mathcal A}
                                      a_{\alpha,ij}a_{\alpha,kl}
\]
indexed by the ordered pairs $(i,j)$ and $(k,l)$. We assume that
\Be\label{e:gram}
          G_{ijij}\le1,\qquad G_{ijkl}=G_{ikjl}=G_{jilk}.
\Ee
The entries need not be nonnegative. However, by the Cauchy--Schwarz
inequality,
\Be\label{e:abs}
   \sum_\alpha |a_{\alpha,ij}a_{\alpha,kl}|
                      \le G_{ijij}^{1/2}G_{klkl}^{1/2}\le1 .
\Ee

For a given quadruple $(i,j,k,l)$ write
\[
       d=b_i-b_j,\quad d'=b_k-b_l,\quad
       e=b_i-b_k,\quad e'=b_j-b_l.
\]
Denote by $\GG$ the set of quadruples for which there exist $h,v\in\R^2$
such that
\Be\label{e:fit}
 \max\{|h-d|,|h-d'|,|v-e|,|v-e'|\}\le A,\qquad |h\cdot v|\le A.
\Ee
\par\noindent\begin{minipage}{\linewidth}
We impose the following additional condition on the rows of the matrix
$(a_{\alpha,ij})$.
\begin{quote}
Whenever $a_{\alpha,ij}a_{\alpha,kl}\ne0$, \eqref{e:fit} holds
with $h=h_\alpha$ and some $v\in\R^2$.
\end{quote}\end{minipage}\par\noindent
In particular, $h$ is fixed for the whole row, whereas $v$ may
depend on $\alpha,i,j,k,l$. In Section~\ref{s:fourier} the vector
$h_\alpha$ will be obtained from a common difference of frequencies.

\begin{theorem}\label{t:gram}
Suppose that $A,M\ge1$, the centers satisfy \eqref{e:pack} and
the matrix satisfies \eqref{e:gram} and the above condition on its
rows. Then for any $q\in\Delta_I$ we have
\Be\label{e:gramthm}
 \begin{split}
 F(q)&=\sum_{i,j,k,l} w_{ijkl}G_{ijkl}
      =\sum_\alpha\left(\sum_{i,j}\sqrt{q_iq_j}\,a_{\alpha,ij}\right)^2\\
     &\le 2080 A^2M^2(1+\HH(q)).
 \end{split}
\Ee
\end{theorem}

\subsection{The second derivative of the fourth order form}
In view of Lemma~\ref{l:max}, it suffices to estimate $F$ and
$-\DD F$ from above by a constant times $1+V$. We shall sum the
two terms in the reflection formula \eqref{e:reflect} in different
orders. For the reflected term we fix a quadruple and put
\[
 T_{ijkl}=\sum_\alpha a_{\alpha,ij}a_{\alpha,kl}\,x_i\cdot S_{h_\alpha}x_l,
 \qquad K_{ijkl}=T_{ijkl}+T_{ikjl}.
\]
For the normal components we fix a row $\alpha$ and write
\[
 \begin{gathered}
 t_i=n_{h_\alpha}\cdot x_i,\qquad
 \lambda_{ij}=\sqrt{q_iq_j}\,a_{\alpha,ij},\\
 U_\alpha=\sum_{i,j}\lambda_{ij}t_i,\qquad
 W_\alpha=\sum_{i,j}\lambda_{ij}t_j .
 \end{gathered}
\]
We suppress the dependence of $t_i$ and $\lambda_{ij}$ on $\alpha$.

\begin{lemma}\label{l:deriv}
With the above notation we have
\begin{align}
 \DD F
 &=\sum_{i,j,k,l} w_{ijkl}K_{ijkl}
         +\sum_\alpha(U_\alpha+W_\alpha)^2\notag\\
 &\quad-\sum_\alpha(U_\alpha-W_\alpha)^2
       -\frac14\sum_{i,j,k,l}w_{ijkl}G_{ijkl}|d-d'|^2 .
 \label{e:id}
\end{align}
Consequently,
\Be\label{e:errors}
        \DD F\ge-\sum_{\GG}w_{ijkl}|K_{ijkl}|
                              -2A^2\sum_{\GG}w_{ijkl}.
\Ee
\end{lemma}

\begin{proof}
Since the $G_{ijkl}$ are independent of $q$ and
$\delta_{ijkl}=d-d'$, it follows from \eqref{e:weight} that
\[
 \DD F=\sum_{i,j,k,l}w_{ijkl}G_{ijkl}
        \left(x_i\cdot x_l+x_j\cdot x_k-\tfrac14|d-d'|^2\right).
\]
We first combine the two scalar products. Reversing both ordered
pairs, that is, making the change $(i,j,k,l)\mapsto(j,i,l,k)$,
we obtain
\begin{align*}
 \sum_{i,j,k,l}w_{ijkl}G_{ijkl}\,x_j\cdot x_k
   &=\sum_{i,j,k,l}w_{jilk}G_{jilk}\,x_i\cdot x_l\\
   &=\sum_{i,j,k,l}w_{ijkl}G_{ijkl}\,x_i\cdot x_l .
\end{align*}
Here we used the symmetry of $w$ and the last equality in
\eqref{e:gram}. Thus the two scalar products give twice the last sum.

\smallskip
\noindent\emph{The sum for a fixed row.}
Expanding $G_{ijkl}$ and summing first over the four indices, we get
\[
 \sum_{i,j,k,l}w_{ijkl}G_{ijkl}\,x_i\cdot x_l
   =\sum_\alpha\sum_{i,j,k,l}
                  \lambda_{ij}\lambda_{kl}\,x_i\cdot x_l .
\]
Fix $\alpha$. In view of \eqref{e:reflect} we can write
\[
          x_i\cdot x_l=x_i\cdot S_{h_\alpha}x_l+2t_it_l .
\]
The same normal $n_{h_\alpha}$ is used for all pairs in this row.
Consequently $t_i$ is independent of $(k,l)$ and $t_l$ is
independent of $(i,j)$. The two ordered pairs run independently
over $I^2$, since the vanishing entries of the row may be left
in the sum. Hence
\[
 \sum_{i,j,k,l}\lambda_{ij}\lambda_{kl}t_it_l
    =\left(\sum_{i,j}\lambda_{ij}t_i\right)
       \left(\sum_{k,l}\lambda_{kl}t_l\right)=U_\alpha W_\alpha .
\]
In the second factor we have simply renamed $(k,l)$ as $(i,j)$.
This is where it is essential to choose $h_\alpha$ for the whole
row. A direction chosen separately for each quadruple need not
allow this factorization.

\smallskip
\noindent\emph{The two pairings.}
Summing the reflected terms first in $\alpha$ gives
\[
 \sum_\alpha\sum_{i,j,k,l}\lambda_{ij}\lambda_{kl}\,
                           x_i\cdot S_{h_\alpha}x_l
      =\sum_{i,j,k,l}w_{ijkl}T_{ijkl}.
\]
This sum occurs twice. In one copy we interchange the middle
indices $j$ and $k$. Since $w_{ikjl}=w_{ijkl}$, we have
\[
 2\sum_{i,j,k,l}w_{ijkl}T_{ijkl}
    =\sum_{i,j,k,l}w_{ijkl}(T_{ijkl}+T_{ikjl})
    =\sum_{i,j,k,l}w_{ijkl}K_{ijkl}.
\]
The equality is between sums. For a fixed quadruple, $T_{ijkl}$
and $T_{ikjl}$ need not agree. The normal components contribute
\[
 4\sum_\alpha U_\alpha W_\alpha
  =\sum_\alpha(U_\alpha+W_\alpha)^2-\sum_\alpha(U_\alpha-W_\alpha)^2 .
\]
Together these identities give \eqref{e:id}.

\smallskip
\noindent\emph{The error terms.}
In the case of exact differences the two endpoints of a pair have
the same normal component. Here we use the fact that the difference
of these components is small. Indeed,
\begin{align*}
 U_\alpha-W_\alpha
    &=\sum_{i,j}\lambda_{ij}(t_i-t_j),\\
 (U_\alpha-W_\alpha)^2
    &=\sum_{i,j,k,l}w_{ijkl}a_{\alpha,ij}a_{\alpha,kl}
                                      (t_i-t_j)(t_k-t_l).
\end{align*}
Whenever $a_{\alpha,ij}a_{\alpha,kl}\ne0$, the row condition gives
$(i,j,k,l)\in\GG$ and
\[
 |t_i-t_j|=|n_{h_\alpha}\cdot(d-h_\alpha)|\le A,\qquad
 |t_k-t_l|=|n_{h_\alpha}\cdot(d'-h_\alpha)|\le A .
\]
Both differences vanish if $h_\alpha=0$. The product
$(t_i-t_j)(t_k-t_l)$ still depends on $\alpha$, so we cannot
combine the signed coefficients into $G_{ijkl}$ at this point.
We take absolute values first, interchange the finite sums and
apply \eqref{e:abs} for each fixed quadruple. This gives
\begin{align*}
 \sum_\alpha(U_\alpha-W_\alpha)^2
 &\le A^2\sum_{\GG}w_{ijkl}
                     \sum_\alpha|a_{\alpha,ij}a_{\alpha,kl}|\\
 &\le A^2\sum_{\GG}w_{ijkl}.
\end{align*}
For the other error, $|d-d'|\le |d-h|+|h-d'|\le2A$ on $\GG$.
Since $|G_{ijkl}|\le1$ and $G_{ijkl}=0$ off $\GG$, we have
\[
 \frac14\left|\sum_{i,j,k,l}w_{ijkl}G_{ijkl}|d-d'|^2\right|
       \le A^2\sum_{\GG}w_{ijkl}.
\]
Finally, off $\GG$ every product $a_{\alpha,ij}a_{\alpha,kl}$
vanishes by the row condition, so $T_{ijkl}=0$. Interchanging
$j$ and $k$ exchanges $h$ and $v$ in \eqref{e:fit} and preserves
$\GG$. Hence $T_{ikjl}$ also vanishes off $\GG$. Dropping the
nonnegative square in \eqref{e:id} now proves \eqref{e:errors}.
\end{proof}

\subsection{Comparison of the two pairings with the longer side}
For $(i,j,k,l)\in I^4$ put
\[
       D=|d|,\qquad R=\max\{|d|,|d'|\},\qquad
       r=\max\{|e|,|e'|\}.
\]
Let $\GG_h=\{(i,j,k,l)\in\GG:R\ge r\}$ and $\chi=\one_{\GG_h}$.
We record the effect of two changes of indices which will be
used for different purposes.
\[
 \begin{array}{c@{\qquad}c@{\qquad}c}
 \text{ordered quadruple}&\text{differences}&\text{lengths}\\[2pt]
 (i,j,k,l)&(d,d',e,e')&(R,r)\\
 (i,k,j,l)&(e,e',d,d')&(r,R)\\
 (k,l,i,j)&(d',d,-e,-e')&(R,r)
 \end{array}
\]
Both changes preserve $\GG$. In \eqref{e:fit} we use $(v,h)$
for the second line and $(h,-v)$ for the third.

The exchange of $j$ and $k$ allows us to take the longer side
first. Indeed, it maps the part of $\GG$ where $R<r$ bijectively
onto the part where $R>r$, and preserves both $w$ and $K$.
Thus for $P_{ijkl}=1$ or $P_{ijkl}=|K_{ijkl}|$,
\[
 \sum_{\GG}w_{ijkl}P_{ijkl}
    =\sum_{\GG_h}w_{ijkl}P_{ijkl}
       +\sum_{\substack{\GG\\ R>r}}w_{ijkl}P_{ijkl}
    \le 2\sum_{\GG_h}w_{ijkl}P_{ijkl}.
\]
The terms with $R=r$ occur only once in the equality. The exchange
of the two ordered pairs, on the other hand, preserves $\GG_h$
itself. We shall use this latter symmetry when summing over $k,l$.

\begin{lemma}\label{l:long}
Let $(i,j,k,l)\in\GG_h$. Then
\begin{alignat}{2}
 |K_{ijkl}|&\le \frac{6A}{D}\,|x_i||x_l|
           &\qquad&\text{if } r>4A,\label{e:long}\\[4pt]
 |K_{ijkl}|&\le 18A\left(\one_{\{r\le4A\}}+\frac1{1+R}\right)|x_i||x_l|
           &&\text{in all cases.}\label{e:kernel}
\end{alignat}
\end{lemma}

\begin{proof}
Fix $(i,j,k,l)\in\GG_h$. Suppose first that $r>4A$. Since
$|d-d'|\le2A$, we have
\[
              R\le D+2A,\qquad D\ge R-2A>2A .
\]
Thus $d=b_i-b_j$ has length comparable to $R$. We keep this
meaning of $d$ in both pairings.

For an exact rectangle the two reflections in the sides would
cancel. In the present case the nonzero coefficients of $T_{ijkl}$
and $T_{ikjl}$ may occur in different rows. To compare the two
sums, we use $S_d$ in the first and $-S_d$ in the second. Indeed,
putting $L=x_i\cdot S_d x_l$, we have by \eqref{e:gram}
\[
 K_{ijkl}=(T_{ijkl}-G_{ijkl}L)+(T_{ikjl}+G_{ikjl}L).
\]
Writing out the two Gram entries gives
\begin{align}
 K_{ijkl}
  &=\sum_\alpha a_{\alpha,ij}a_{\alpha,kl}\,
                     x_i\cdot(S_{h_\alpha}-S_d)x_l\notag\\
  &\quad+\sum_\beta a_{\beta,ik}a_{\beta,jl}\,
                     x_i\cdot(S_{h_\beta}+S_d)x_l .
 \label{e:subtract}
\end{align}
In particular the cancellation of the two multiples of $L$
takes place after summation over the rows.

For the first sum, $a_{\alpha,ij}a_{\alpha,kl}\ne0$ implies
$|h_\alpha-d|\le A$, so $|h_\alpha|\ge D-A>0$. By \eqref{e:minus},
\[
 |x_i\cdot(S_{h_\alpha}-S_d)x_l|
     \le\frac{2|h_\alpha-d|}{D}|x_i||x_l|
     \le\frac{2A}{D}|x_i||x_l| .
\]
Multiplying by $|a_{\alpha,ij}a_{\alpha,kl}|$ and summing in
$\alpha$, we get the same bound for the absolute value of the
first sum by \eqref{e:abs}.

For the second sum, fix $\beta$ with $a_{\beta,ik}a_{\beta,jl}\ne0$.
The first pair is now $(i,k)$, whose difference is $e$. Thus
the vector fixed by this row plays the role of the shorter side.
Write $v=h_\beta$. Applying the row condition to $(i,k,j,l)$
in the second line of the table, we obtain
\[
 |v-e|,\ |v-e'|\le A,\qquad
 |h-d|,\ |h-d'|\le A,\qquad |v\cdot h|\le A
\]
for some $h$, which may depend on the two pairs and on $\beta$.
In particular $|v|\ge r-A>3A$.

The point is to keep $v$ in the scalar product with $d$.
Writing $v\cdot d=v\cdot h+v\cdot(d-h)$, we get
\Be\label{e:key}
 \frac{2|v\cdot d|}{|v|D}
 \le\frac{2\big(|v\cdot h|+|v||d-h|\big)}{|v|D}
 \le\frac{2A}{D}\left(1+\frac1{|v|}\right)\le\frac{4A}{D}.
\Ee
Hence \eqref{e:plus} bounds $|x_i\cdot(S_v+S_d)x_l|$ by
$4A|x_i||x_l|/D$. By \eqref{e:abs} for $(i,k),(j,l)$, we have
$\sum_\beta|a_{\beta,ik}a_{\beta,jl}|\le1$. Adding the bounds for
the two sums in \eqref{e:subtract} proves \eqref{e:long}.
Thus even the pairing corresponding to the shorter side gives
decay in the length of the longer side.

Since $1+R\le1+D+2A\le3D$ in this case, \eqref{e:kernel} follows.
If $r\le4A$, we use $|S_{h_\alpha}x_l|=|x_l|$ and \eqref{e:abs}
in each of the two sums defining $K_{ijkl}$. This gives
$|K_{ijkl}|\le2|x_i||x_l|$, also when one of the sides vanishes.
\end{proof}

\begin{figure}[htb]
\centering
\begin{tikzpicture}[x=1cm,y=1cm,>=Stealth,font=\small]
  \foreach \x in {0,5.1}{
   \fill[black!6] (\x-.25,-.23) rectangle (\x+.25,2.33);
   \draw[black!42,densely dashed] (\x-.25,-.23) rectangle (\x+.25,2.33);
  }
  \draw[thick,->] (0,2.1)--(5.1,2.1) node[midway,above] {$h$};
  \draw[thick,->] (0,0)--(5.1,0) node[midway,below] {$h$};
  \draw[thick,->] (0,0)--(0,2.1) node[midway,left=10pt] {$v$};
  \draw[thick,->] (5.1,0)--(5.1,2.1) node[midway,right=10pt] {$v$};
  \draw (0,.21)--(.21,.21)--(.21,0);
  \foreach \x in {0,5.1}{\foreach \y in {0,2.1}{\fill (\x,\y) circle(1.3pt);}}
  \node[above left=9pt] at (0,2.1) {$\xi_2$};
  \node[above right=9pt] at (5.1,2.1) {$\xi_1$};
  \node[below left=9pt] at (0,0) {$\xi_4$};
  \node[below right=9pt] at (5.1,0) {$\xi_3$};
  \begin{scope}[xshift=7.35cm]
   \draw[thick,->] (0,0)--(4.15,0) node[below] {$d=h$};
   \draw[thick,->] (0,0)--(0,2.1) node[above] {$v$};
   \draw[thick,->] (0,0)--(.88,2.1) node[above] {$e$};
   \draw[densely dashed] (0,2.1)--(.88,2.1);
   \draw (0,.21)--(.21,.21)--(.21,0);
   \node[anchor=west] at (1.28,1.56) {$|e-v|\le A$};
   \node[anchor=west] at (1.28,.86) {$v\cdot h=0$};
  \end{scope}
\end{tikzpicture}
\caption{The same difference $h$ occurs on opposite sides.
The angle between $e$ and $d$ may differ from a right angle
even when $d=h$ and $v\perp h$.}
\label{fig:short}
\end{figure}
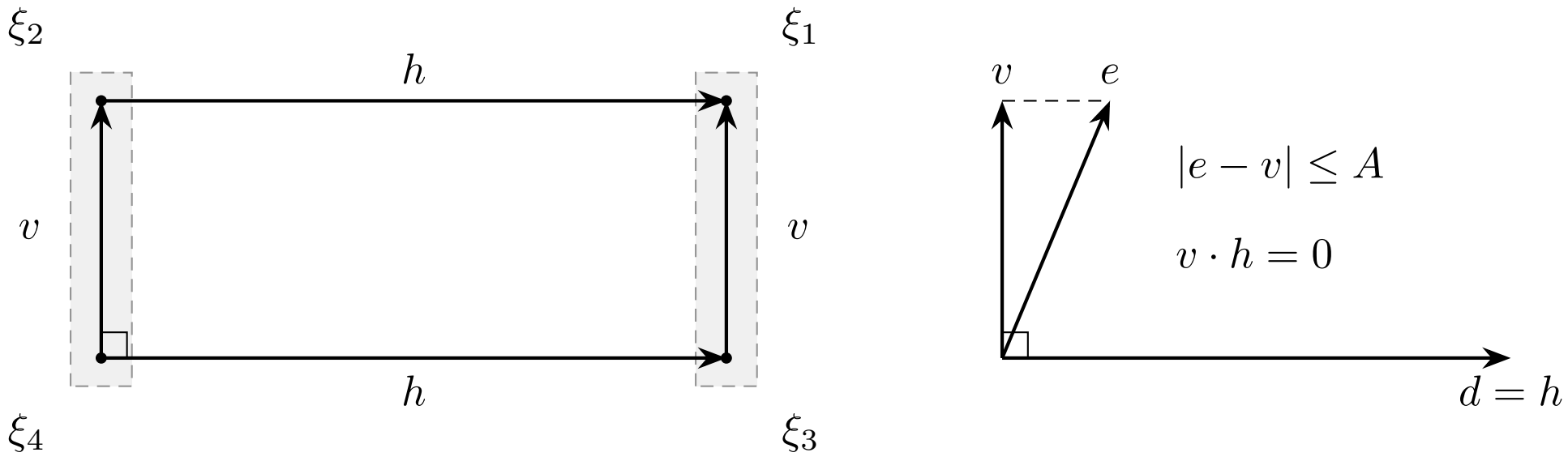

\begin{remark}
We illustrate the importance of using $v$ in \eqref{e:key}.
Consider the configuration in Figure~\ref{fig:short}, where
$h=\xi_1-\xi_2=\xi_3-\xi_4$ and $v=\xi_1-\xi_3=\xi_2-\xi_4$.
For example, take $A=2$, $D>12$ and
\[
    d=d'=h=(D,0),\qquad e=e'=(1,10),\qquad v=(0,10).
\]
These vectors satisfy \eqref{e:fit}. We have $S_v+S_d=0$, whereas
\[
   S_e+S_d=
   \frac1{101}\begin{pmatrix}-99&20\\20&99\end{pmatrix}
             +\begin{pmatrix}1&0\\0&-1\end{pmatrix}
       =\frac1{101}\begin{pmatrix}2&20\\20&-2\end{pmatrix}.
\]
The off-diagonal entry stays equal to $20/101$ as $D$ tends to
infinity. Thus replacing $v$ by $e$ in \eqref{e:key} would prevent
us from obtaining \eqref{e:long}.
\end{remark}

\subsection{Counting the remaining two indices}
We next show how the factor $(1+R)^{-1}$ in \eqref{e:kernel}
enters into the summation. We use the notation
$\chi_{ijkl}=\one_{\GG_h}(i,j,k,l)$.

\begin{lemma}\label{l:count}
For any fixed $i,j$ we have
\begin{align}
       \sum_{k,l}\chi_{ijkl}&\le6M^2(1+D),\label{e:count}\\
       \sum_{k,l}\chi_{ijkl}\left(\one_{\{r\le4A\}}
                    +\frac1{1+R}\right)&\le7M^2 .\label{e:countw}
\end{align}
\end{lemma}

\begin{proof}
Fix $i,j$ and consider the pairs $(k,l)$ for which $\chi_{ijkl}=1$.
First observe that once $k$ is given,
\[
             |b_l-(b_k-d)|=|d-d'|\le2A .
\]
Thus there are at most $M$ choices for $l$, by \eqref{e:pack}.
It remains to count the possible indices $k$. Since $r\le R$,
\[
              |b_i-b_k|=|e|\le r\le R\le D+2A .
\]
If $D\le4A$, the disc of radius $6A$ about $b_i$ contains all
these centers, giving at most $M$ choices for $k$.

Suppose $D>4A$. The disc of radius $D+2A$ would give a count
quadratic in $D$. To obtain a linear bound we use the near
orthogonality in \eqref{e:fit} to confine $b_k$ to a strip.

Choose $h,v$ as in \eqref{e:fit}. Since $|v|\le |e|+A\le D+3A$,
we have
\begin{align*}
 |d\cdot e|
 &=|d\cdot(e-v)+(d-h)\cdot v+h\cdot v|\\
 &\le DA+A(D+3A)+A\le 2AD+4A^2\le3AD .
\end{align*}
Writing $e=s\,d/D+t\,n_d$, we have therefore
\[
               |s|=\frac{|d\cdot e|}{D}\le3A,\qquad
               |t|\le |e|\le2D .
\]
Thus the possible $b_k=b_i-e$ lie in a rectangle of width $6A$
and length $4D$ as in Figure~\ref{fig:strip}. Divide $[-2D,2D]$
in the $t$ variable into
$\lceil4D\rceil$ intervals of length at most one. The part
corresponding to each interval has diameter at most
$\sqrt{36A^2+1}\le64A$ and hence contains at most $M$ centers
counted with multiplicity. This gives at most
$M\lceil4D\rceil\le6M(1+D)$ choices for $k$ and at most $M$
choices for $l$ per $k$, proving \eqref{e:count}.

\begin{figure}[htb]
\centering
\begin{tikzpicture}[x=.30cm,y=.30cm,>=Stealth,font=\small]
  \fill[black!4] (-16,-3) rectangle (16,3);
  \fill[black!18] (-7,-3) rectangle (-6,3);
  \foreach \i in {-15,-14,...,15}
    \draw[black!23,thin] (\i,-3)--(\i,3);
  \draw[black!65] (-16,-3) rectangle (16,3);
  \draw[black!70,<->] (-16,4.2)--(16,4.2)
        node[midway,fill=white,text=black] {$4D$};
  \draw[black!70,<->] (17.1,-3)--(17.1,3)
        node[midway,right,black] {$6A$};
  \draw[black!60,densely dashed] (-16,0)--(16,0);
  \draw[black!70,->] (0,-8)--(0,0) node[pos=.42,right,black] {$d$};
  \draw[black!70,->] (-6.5,.85)--(-6.5,-7.15) node[pos=.62,left,black] {$-d$};
  \draw[black!60] (-6.5,-7.15) circle[radius=2];
  \fill (0,0) circle(1.3pt) node[above right=2pt,fill=white,inner sep=1.2pt,text=black] {$b_i$};
  \fill (0,-8) circle(1.3pt) node[right,black] {$b_j$};
  \fill (-6.5,.85) circle(1.3pt) node[above left=2pt,fill=white,inner sep=1.2pt,text=black] {$b_k$};
  \draw[black!55] (-6.5,-7.15)--(-9.5,-7.15) node[left,black] {$b_k-d$};
  \fill (-6.5,-7.15) circle(1pt);
  \draw[black!55] (-5.7,-7.65)--(-4.12,-8.65) node[right,black] {$b_l$};
  \fill (-5.7,-7.65) circle(1.3pt);
\end{tikzpicture}
\caption{Each slice allows at most $M$ choices of $k$. For each $k$,
the disc of radius $2A$ allows at most $M$ choices of $l$.}
\label{fig:strip}
\end{figure}
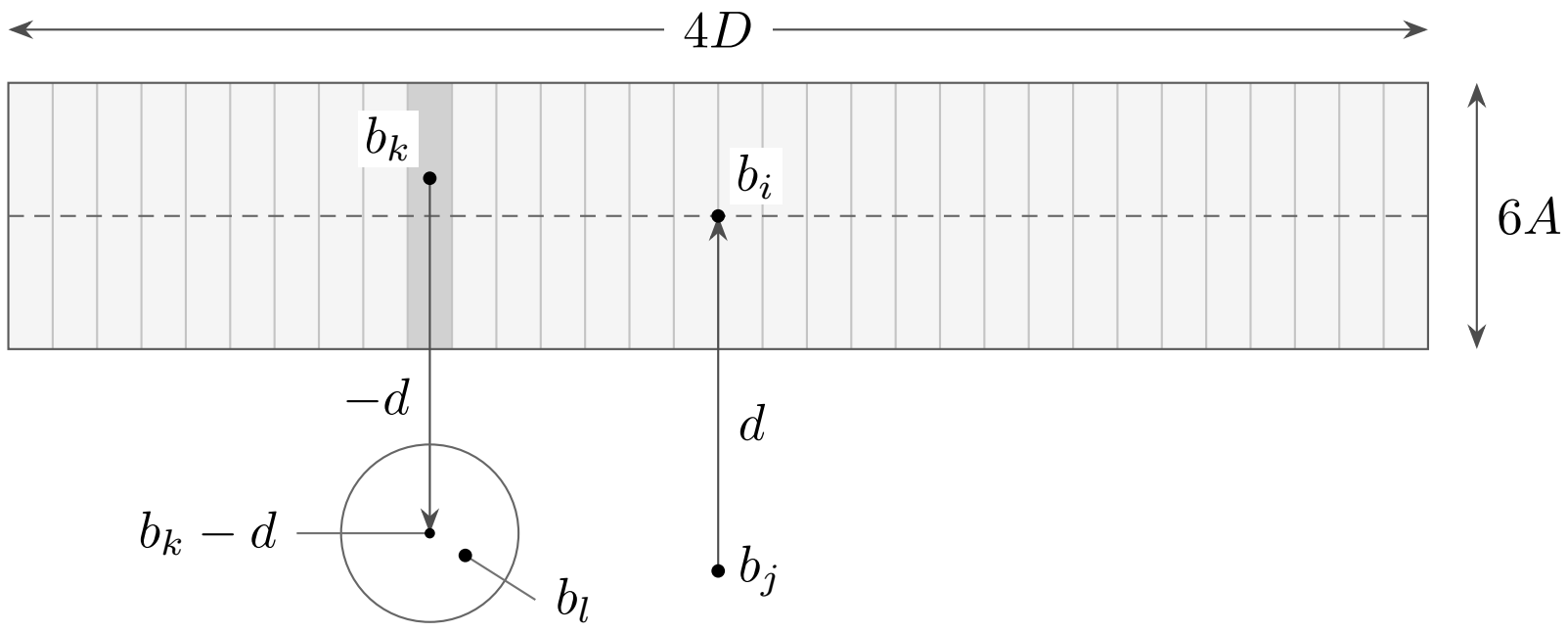

For \eqref{e:countw} we distinguish the two terms in the weight.
If $r\le4A$, then $|b_i-b_k|\le4A$, so there are at most $M$
choices for $k$ whatever the size of $D$. For the other term we
use $R\ge D$ to cancel the factor $1+D$ in \eqref{e:count}. Thus
\[
 \sum_{k,l}\chi_{ijkl}\one_{\{r\le4A\}}\le M^2,\qquad
 \sum_{k,l}\frac{\chi_{ijkl}}{1+R}
       \le \frac{1}{1+D}\sum_{k,l}\chi_{ijkl}\le6M^2 .
\]
Adding proves \eqref{e:countw}.
\end{proof}

\begin{proof}[Proof of Theorem~\ref{t:gram}]
The estimates of Lemma~\ref{l:count} are for fixed $i,j$.
The weight $w_{ijkl}$ still involves all four indices. We use the
symmetry under the exchange of the ordered pairs to remove the
dependence on $k,l$ from the weight. Let $a_{ijkl},b_{ijkl}$ be nonnegative
arrays satisfying
\[
 \begin{gathered}
 a_{ijkl}=a_{klij},\qquad b_{ijkl}=b_{klij},\\
 \sum_{k,l}a_{ijkl}\le u_{ij},\qquad
 \sum_{k,l}b_{ijkl}\le v_{ij}.
 \end{gathered}
\]
We claim that
\Be\label{e:marginal}
 \begin{split}
 &\sum_{i,j,k,l} w_{ijkl}\big(a_{ijkl}+b_{ijkl}|x_i||x_l|\big)\\
 &\hspace{2cm}\le\sum_{i,j}q_iq_j
       \left(u_{ij}+\frac{|x_i|^2+|x_j|^2}{2}v_{ij}\right).
 \end{split}
\Ee
Indeed, $2w_{ijkl}\le q_iq_j+q_kq_l$. After multiplication by
$a_{ijkl}$ the two terms give equal sums, since
\[
 \sum_{i,j,k,l}q_kq_l a_{ijkl}
   =\sum_{i,j,k,l}q_iq_j a_{klij}
   =\sum_{i,j,k,l}q_iq_j a_{ijkl}.
\]
It follows that the first sum on the left of \eqref{e:marginal}
is at most $\sum_{i,j}q_iq_j\sum_{k,l}a_{ijkl}$.

For the second sum we include the two lengths in the application
of the arithmetic-geometric mean inequality. We have
\[
  2\big(\sqrt{q_iq_j}|x_i|\big)\big(\sqrt{q_kq_l}|x_l|\big)
       \le q_iq_j|x_i|^2+q_kq_l|x_l|^2 .
\]
Now $l$ is the second index of the second pair. When the pairs
are exchanged, it becomes the second index of the first pair.
Consequently
\begin{align*}
 \sum_{i,j,k,l}q_kq_l|x_l|^2 b_{ijkl}
   &=\sum_{i,j,k,l}q_iq_j|x_j|^2 b_{klij}\\
   &=\sum_{i,j}q_iq_j|x_j|^2\sum_{k,l}b_{ijkl}.
\end{align*}
The term containing $|x_i|^2$ is already in the desired form.
This proves \eqref{e:marginal}. In particular the sum over $k,l$
in both terms is now free of the factors $|x_k|$ and $|x_l|$.

We apply \eqref{e:marginal} with
\[
 a_{ijkl}=\chi_{ijkl},\qquad
 b_{ijkl}=\omega_{ijkl}:=\chi_{ijkl}
                    \left(\one_{\{r\le4A\}}+\frac1{1+R}\right).
\]
Both arrays are unchanged when $(i,j)$ and $(k,l)$ are exchanged.
By Lemma~\ref{l:count} we may take
$u_{ij}=6M^2(1+D)$ and $v_{ij}=7M^2$. Write
\[
 I_1=\sum_{i,j,k,l}w_{ijkl}\chi_{ijkl},\qquad
 I_2=\sum_{i,j,k,l}w_{ijkl}\omega_{ijkl}|x_i||x_l|.
\]
Keeping the two terms separate in \eqref{e:marginal}, we get
\begin{align*}
 I_1&\le6M^2\sum_{i,j}q_iq_j(1+|x_i-x_j|)
                   \le6M^2(2+V),\\
 I_2&\le\frac{7M^2}{2}\sum_{i,j}q_iq_j(|x_i|^2+|x_j|^2)=7M^2 V.
\end{align*}
Here we used $|x_i-x_j|\le |x_i|+|x_j|
\le1+\tfrac12(|x_i|^2+|x_j|^2)$ and
$\sum_{i,j}q_iq_j|x_i|^2=\sum_i q_i|x_i|^2=V$.
In particular
\[
                      I_1+I_2\le M^2(12+13V).
\]

Finally, by the exchange of $j$ and $k$ preceding Lemma~\ref{l:long}
and by \eqref{e:kernel},
\[
 \sum_{\GG}w_{ijkl}\le2I_1,\qquad
 \sum_{\GG}w_{ijkl}|K_{ijkl}|
    \le2\sum_{\GG_h}w_{ijkl}|K_{ijkl}|\le36A I_2 .
\]
Using \eqref{e:abs} and \eqref{e:errors} we conclude that
\[
 F(q)\le 2I_1,\qquad -\DD F(q)\le4A^2 I_1+36A I_2 .
\]
Since $A\ge1$, both right hand sides are bounded by
\[
 40A^2(I_1+I_2)\le520A^2M^2(1+V).
\]
The function $F$ is continuous on $\Delta_I$ and its derivatives
along \eqref{e:line} exist by \eqref{e:weight}. Lemma~\ref{l:max}
with $U=W=520A^2M^2$ now gives
$F(q)\le1040A^2M^2(1+\HH(q))$, which implies \eqref{e:gramthm}.
\end{proof}

\section{Proof of Theorem \texorpdfstring{\ref{t:entropy}}{1.2}}\label{s:fourier}

In this section we apply Theorem~\ref{t:gram} to the fourth moment
of a sum of functions. We first treat the case of Schwartz functions
and then use an approximation argument.

\subsection{The Gram matrix and approximate rectangles}
In passing from Plancherel's formula to a finite sum we shall need
to keep track of the points at which several functions are nonzero
simultaneously. For this purpose we use the following lemma.

\begin{lemma}\label{l:finite}
Let $P$ be a finite set and let $u_p\in L_2(\Omega;\C)$, $p\in P$,
where $(\Omega,\sigma)$ is a measure space. Fix measurable
representatives of the $u_p$'s. There exist finitely many real
rows $(a_{\alpha,p})_{p\in P}$ and points $z_\alpha\in\Omega$ such
that
\Be\label{e:finite}
 \sum_\alpha a_{\alpha,p}a_{\alpha,r}
             =\operatorname{Re}\int_\Omega u_p\overline{u_r}\dd\sigma
                \qquad(p,r\in P)
\Ee
and, for every $\alpha$,
\Be\label{e:mark}
              a_{\alpha,p}\ne0\quad\Longrightarrow\quad
                                           u_p(z_\alpha)\ne0.
\Ee
\end{lemma}

\begin{proof}
\emph{Step~1. A partition of $\Omega$.}
We group together the points $z$ at which the same entries
of $(u_p(z))_{p\in P}$ are nonzero. Put
\[
 S(z)=\{p\in P:u_p(z)\ne0\},\qquad
 \Omega_S=\{z\in\Omega:S(z)=S\},\quad S\subseteq P .
\]
Since $P$ is finite and the $u_p$'s are measurable, each $\Omega_S$
is measurable. Every $z$ belongs to $\Omega_{S(z)}$ and to no other
member of the family. Thus
\[
                   \Omega=\bigsqcup_{S\subseteq P}\Omega_S .
\]
On $\Omega_S$ the function $u_p$ is nowhere zero if $p\in S$ and
is identically zero if $p\notin S$. On extending functions by zero
off $\Omega_S$, the spaces $L_2(\Omega_S;\C)$ become mutually
orthogonal subspaces of $L_2(\Omega;\C)$.

\smallskip
\noindent\emph{Step~2. Expansion on each set $\Omega_S$.}
Write $u_p^S=u_p|_{\Omega_S}$. We take the real linear span
\[
             E_S=\operatorname{span}_{\R}\{u_p^S:p\in P\}
\]
with the real inner product
\[
       \langle f,g\rangle_S
          =\operatorname{Re}\int_{\Omega_S}f\overline g\dd\sigma .
\]
Since $u_p^S=0$ for $p\notin S$, we have $m_S=\dim_{\R}E_S\le\#S$.
Choose an orthonormal basis $e_{S,1},\ldots,e_{S,m_S}$ of $E_S$.
Then
\[
 u_p^S=\sum_{j=1}^{m_S}a_{(S,j),p}e_{S,j},\qquad
 a_{(S,j),p}=\langle u_p^S,e_{S,j}\rangle_S .
\]
Taking the inner product of the expansions of $u_p^S$ and $u_r^S$,
we obtain
\[
 \operatorname{Re}\int_{\Omega_S}u_p\overline{u_r}\dd\sigma
       =\sum_{j=1}^{m_S}a_{(S,j),p}a_{(S,j),r}.
\]

\smallskip
\noindent\emph{Step~3. The choice of a point for each row.}
Summing the last equality over the disjoint sets $\Omega_S$ gives
\eqref{e:finite} with $\alpha=(S,j)$. There are at most
$2^{\#P}\#P$ rows. Sets for which $m_S=0$ contribute no rows.
For each $S$ with $m_S>0$ choose any point $z_S\in\Omega_S$ and
put $z_{(S,j)}=z_S$ for all $1\le j\le m_S$. Indeed,
$a_{(S,j),p}\ne0$ implies $u_p^S\ne0$ in $L_2(\Omega_S;\C)$, so
$p\in S$. By Step~1, $u_p$ is nonzero at every point of $\Omega_S$,
in particular at $z_S$. This proves \eqref{e:mark} simultaneously
for all the nonzero entries of the row.
\end{proof}

To see why we partition $\Omega$ before choosing a basis, take
$u_1=\one_{[0,1]}$ and $u_2=\one_{[2,3]}$ on the real line with
Lebesgue measure. The orthonormal basis $e_\pm=(u_1\pm u_2)/\sqrt2$
of their real span gives the two rows $a_\pm=(1,\pm1)/\sqrt2$.
The off-diagonal entry in \eqref{e:finite} is correct, since
\[
 \sum_{\alpha\in\{+,-\}}a_{\alpha,1}a_{\alpha,2}
    =\tfrac12-\tfrac12=0,\qquad
 \sum_{\alpha\in\{+,-\}}|a_{\alpha,1}a_{\alpha,2}|=1 .
\]
Yet neither row satisfies \eqref{e:mark}, since the supports are
disjoint. In Lemma~\ref{l:deriv} we took absolute values before
summing over the rows, so cancellation in a Gram entry would
give us no information about the terms we have to estimate.

\smallskip
\noindent\emph{The Gram matrix of the products.}
Let $g_i$, $i\in I$, be Schwartz functions on $\R^3$. To see how
the matrix in Section~\ref{s:gram} arises, write
\[
 \left\|\sum_i\sqrt{q_i}\,g_i\right\|_4^4
   =\left\|\sum_{i,j}\sqrt{q_iq_j}\,g_i\overline{g_j}\right\|_2^2 .
\]
The coefficients $\sqrt{q_iq_j}$ are real. Thus, on expanding the
square on the right, we obtain the quadratic form of the real Gram
matrix of the products $g_i\overline{g_j}$. Its entries are
\[
 G_{ijkl}=\operatorname{Re}\int_{\R^3}
             g_i\overline{g_j}\,\overline{g_k}g_l\dd X .
\]
By Plancherel's theorem we obtain the same matrix from the functions
\[
                  u_{ij}=\F^{-1}(g_i\overline{g_j}).
\]
Here the choice of the ordered pairs is important. The product
$g_i\overline{g_j}$ involves differences of frequencies from the
$i$th and $j$th caps. By \eqref{e:mark}, all the pairs which occur
in one row will have a common difference. Its horizontal projection
will give the vector $h_\alpha$ used to factor the sum in
Lemma~\ref{l:deriv}. We first explain the geometry of this difference.

\smallskip
\noindent\emph{A geometric observation.}
Suppose that we can find four points
\[
 z_1\in\CC_A(b_i),\quad z_2\in\CC_A(b_j),\quad
 z_3\in\CC_A(b_k),\quad z_4\in\CC_A(b_l)
\]
such that $z_1-z_2=z_3-z_4$. We claim that the centers satisfy
\eqref{e:fit}, with $h$ equal to the horizontal projection of this
common difference.

Indeed, write $z_a=(\xi_a,\tau_a)$ for $1\le a\le4$. The horizontal
coordinates give
\[
        h=\xi_1-\xi_2=\xi_3-\xi_4,\qquad
        v=\xi_1-\xi_3=\xi_2-\xi_4 .
\]
Thus $\xi_1,\xi_2,\xi_4,\xi_3$, in this order, form a possibly
degenerate parallelogram. Recall that
\[
    d=b_i-b_j,\quad d'=b_k-b_l,\quad e=b_i-b_k,\quad e'=b_j-b_l .
\]
Each $\xi_a$ is at distance at most $A/2$ from the corresponding
center. Comparing the four sides, we get
\begin{align*}
 |h-d|  &\le |\xi_1-b_i|+|\xi_2-b_j|\le A,\\
 |h-d'| &\le |\xi_3-b_k|+|\xi_4-b_l|\le A,\\
 |v-e|  &\le |\xi_1-b_i|+|\xi_3-b_k|\le A,\\
 |v-e'| &\le |\xi_2-b_j|+|\xi_4-b_l|\le A.
\end{align*}
The estimate for $h\cdot v$ comes from the vertical coordinates.
As in the discussion of \eqref{e:exact}, we apply the polarization
identity to the two pairs with the same difference $h$. We have
\begin{align*}
 |\xi_1|^2-|\xi_2|^2&=(\xi_1+\xi_2)\cdot h,\\
 |\xi_3|^2-|\xi_4|^2&=(\xi_3+\xi_4)\cdot h .
\end{align*}
Subtracting and using $\xi_1-\xi_3=\xi_2-\xi_4=v$, we obtain
\[
      2h\cdot v=|\xi_1|^2-|\xi_2|^2-|\xi_3|^2+|\xi_4|^2 .
\]
Now write $\tau_a=|\xi_a|^2+\rho_a$, where $|\rho_a|\le A/2$.
Since $\tau_1-\tau_2-\tau_3+\tau_4=0$, it follows that
\[
 2h\cdot v=-\rho_1+\rho_2+\rho_3-\rho_4,\qquad
 |h\cdot v|\le\frac12\sum_{a=1}^4|\rho_a|\le A .
\]
This proves \eqref{e:fit}. Notice that only the vertical errors
enter the estimate for $h\cdot v$. If we replace $v$ by $e$, for
example, the additional term $h\cdot(e-v)$ can be of order $A|h|$,
as illustrated in Figure~\ref{fig:short}.

We now show that the same difference $z_1-z_2$ can be used for
all the nonzero entries of a given row.

\begin{lemma}\label{l:fourier}
Let $g_i$ be Schwartz functions on $\R^3$ satisfying $\|g_i\|_4\le1$
and $\supp\wh g_i\subset\CC_A(b_i)$. Then there are real numbers
$a_{\alpha,ij}$ and vectors $h_\alpha$ satisfying the matrix
conditions in Theorem~\ref{t:gram} such that, for all $q\in\Delta_I$,
\Be\label{e:fourier}
          \left\|\sum_i\sqrt{q_i}\,g_i\right\|_4^4
                   =\sum_{i,j,k,l}w_{ijkl}G_{ijkl}.
\Ee
\end{lemma}

\begin{proof}
Apply Lemma~\ref{l:finite} with $P=I\times I$ and $\Omega=\R^3$
to the continuous representatives of the functions $u_{ij}$ above.
By \eqref{e:finite} and Plancherel's theorem,
\begin{align}
 \sum_\alpha a_{\alpha,ij}a_{\alpha,kl}
 &=\operatorname{Re}\int_{\R^3}u_{ij}(z)\overline{u_{kl}(z)}\dd z
       \notag\\
 &=\operatorname{Re}\int_{\R^3}g_i\overline{g_j}\,
                              \overline{g_k}g_l\dd X=G_{ijkl}.
 \label{e:coeff}
\end{align}
Interchanging $j$ and $k$ in the last integrand leaves it unchanged.
Interchanging $i$ with $j$ and $k$ with $l$ simultaneously replaces
it by its complex conjugate. Taking real parts gives both equalities
in \eqref{e:gram}. Moreover, by H\"older's inequality,
\[
    G_{ijij}=\int_{\R^3}|g_i|^2|g_j|^2\dd X
                       \le\|g_i\|_4^2\|g_j\|_4^2\le1 .
\]
Expanding the fourth moment as above and using \eqref{e:coeff}, we get
\begin{align*}
 \left\|\sum_i\sqrt{q_i}\,g_i\right\|_4^4
 &=\sum_{i,j,k,l}w_{ijkl}G_{ijkl}\\
 &=\sum_\alpha
         \left(\sum_{i,j}\sqrt{q_iq_j}\,a_{\alpha,ij}\right)^2 .
\end{align*}
In particular, the same matrix gives \eqref{e:fourier} for all $q$.

We turn to the condition on the rows. Fix $\alpha$ and let
$z_\alpha$ be the point supplied by Lemma~\ref{l:finite} for this
row. Denote by $\pi(\xi,\tau)=\xi$ the horizontal projection and set
\[
                         h_\alpha=\pi(-z_\alpha).
\]
We make this choice before fixing any of the indices $i,j,k,l$.

For every pair $(i,j)$ with $a_{\alpha,ij}\ne0$, we have
$u_{ij}(z_\alpha)\ne0$ by \eqref{e:mark}. By our convention for
the Fourier transform, $\F^{-1}f(z)=\wh f(-z)$ and
$\wh{\overline{g_j}}(w)=\overline{\wh g_j(-w)}$. Hence
\begin{align*}
 0\ne u_{ij}(z_\alpha)
  &=\wh{g_i\overline{g_j}}(-z_\alpha)
    =(\wh g_i*\wh{\overline{g_j}})(-z_\alpha)\\
  &=\int_{\R^3}\wh g_i(y)\,\overline{\wh g_j(y+z_\alpha)}\dd y .
\end{align*}
Consequently there is a point $y_{ij}$ such that
\[
        \wh g_i(y_{ij})\ne0,\qquad \wh g_j(y_{ij}+z_\alpha)\ne0 .
\]
Choose one such $y_{ij}$ for each nonzero entry of the row.
The points $y_{ij}$ may vary with the pair, but the displacement
$z_\alpha$ is the same for all of them.

Take now any two pairs for which $a_{\alpha,ij}a_{\alpha,kl}\ne0$.
By the support assumptions we have
\begin{align*}
 z_1&=y_{ij}\in\CC_A(b_i), & z_2&=y_{ij}+z_\alpha\in\CC_A(b_j),\\
 z_3&=y_{kl}\in\CC_A(b_k), & z_4&=y_{kl}+z_\alpha\in\CC_A(b_l).
\end{align*}
These points satisfy
\Be\label{e:common}
                       z_1-z_2=z_3-z_4=-z_\alpha .
\Ee
If an index occurs in both pairs, the two points in the corresponding
cap need not coincide. Writing $z_a=(\xi_a,\tau_a)$ as before, we
can now apply the geometric observation preceding the lemma. It
gives \eqref{e:fit} with
\[
      h=\xi_1-\xi_2=\pi(-z_\alpha)=h_\alpha,\qquad
      v=\xi_1-\xi_3 .
\]
Thus $v$ may depend on the two pairs, while $h_\alpha$ is fixed
throughout the row, as required in Theorem~\ref{t:gram}. In
particular we have verified the row condition even for a quadruple
for which the sum in \eqref{e:coeff} vanishes by cancellation.
\end{proof}

\subsection{Passage to general functions in \texorpdfstring{$L_4$}{L4}}
To apply Lemma~\ref{l:fourier} to general $L_4$ functions we
shall slightly enlarge the caps. We have to preserve the bound
$M$ in \eqref{e:pack} and the masses $q_i$ in \eqref{e:entropy}.

\begin{proof}[Proof of Theorem~\ref{t:entropy}]
We may assume that $\mu>0$.

\smallskip
\noindent\emph{Step~1. Enlargement of the caps.}
We claim that there exists $B_0>A$ such that
\Be\label{e:stable}
          \#\{i:|b_i-y|\le64B\}\le M,\quad
                  y\in\R^2,\quad A<B<B_0 .
\Ee
Otherwise we can find $B_n\downarrow A$ and $y_n\in\R^2$ for
which the sets
\[
                J_n=\{i\in I:|b_i-y_n|\le64B_n\}
\]
satisfy $\#J_n>M$. As $I$ has only finitely many subsets,
there is a subsequence on which $J_n$ is a fixed set $J$.
Fixing $i_0\in J$, we see that $|y_n|\le |b_{i_0}|+64B_n$
on this subsequence. Passing to a further subsequence, we may
assume $y_n\to y$. For each $i\in J$ we then have
\[
           |b_i-y|\le64B_n+|y_n-y|\longrightarrow64A .
\]
Thus the closed disc of radius $64A$ about $y$ contains all the
centers indexed by $J$, contradicting \eqref{e:pack}. This is
where the use of closed discs is important.

\smallskip
\noindent\emph{Step~2. Approximation with prescribed Fourier support.}
Fix $A<B<B_0$. Choose a nonnegative function $\phi\in C_c^\infty(\R^3)$
supported in the unit ball with $\int\phi=1$. Put
\[
 \phi_n(z)=n^3\phi(nz),\qquad
 \psi_n(X)=\wh{\phi_n}(X)=\wh\phi(X/n),\qquad f_{i,n}=\psi_n f_i .
\]
Since $|\psi_n|\le\|\phi_n\|_1=1$ and $\psi_n(X)\to\wh\phi(0)=1$,
we have $\|f_{i,n}\|_4\le\|f_i\|_4$ and $f_{i,n}\to f_i$ in $L_4$
by dominated convergence. We show that, for all sufficiently large
$n$, $f_{i,n}$ has a Schwartz representative with Fourier support
in $\CC_B(b_i)$.

For every integer $m\ge0$, H\"older's inequality gives
\[
 \int_{\R^3}(1+|X|)^m|f_{i,n}(X)|\dd X
       \le\|(1+|\cdot|)^m\psi_n\|_{4/3}\|f_i\|_4<\infty .
\]
In particular $f_{i,n}\in L_1$, so its distributional Fourier
transform is represented by the ordinary Fourier integral.
Indeed, testing the integral against a Schwartz function $u$ and
applying Fubini's theorem gives $\int f_{i,n}\wh u$.
The higher moments justify differentiation under the integral
and give, for every multi-index $\beta$,
\[
 \partial_z^\beta\wh{f_{i,n}}(z)
    =\int_{\R^3}(-2\pi\mathrm{i}X)^\beta
                       f_{i,n}(X)e^{-2\pi i X\cdot z}\dd X .
\]
This proves smoothness. To locate the support we use the hypothesis
on $f_i$ in its distributional form
\Be\label{e:test}
 \langle\wh f_i,u\rangle=\int_{\R^3} f_i(X)\wh u(X)\dd X=0
 \quad\text{if }u\in C_c^\infty(\R^3\setminus\CC_A(b_i)).
\Ee
For a fixed $z$ take $u_z(w)=\phi_n(w-z)$. Since
$\wh{u_z}(X)=e^{-2\pi i X\cdot z}\psi_n(X)$, we have
\[
 \wh{f_{i,n}}(z)=\int_{\R^3} f_i(X)\wh{u_z}(X)\dd X
                     =\langle\wh f_i,u_z\rangle .
\]
The support of $u_z$ lies in the closed ball of radius $1/n$
about $z$. Thus \eqref{e:test} gives
\[
 \supp\wh{f_{i,n}}\subset
       \{z:\dist(z,\CC_A(b_i))\le1/n\}.
\]
Each $\CC_A(b_i)$ is a compact subset of the interior of
$\CC_B(b_i)$. Since $I$ is finite, for all sufficiently large $n$
the set on the right lies in $\CC_B(b_i)$ for every $i$.
It follows that $\wh{f_{i,n}}\in C_c^\infty(\R^3)$, and Fourier
inversion gives the asserted Schwartz representative.

\smallskip
\noindent\emph{Step~3. Keeping the masses fixed.}
The hypothesis $\|g_i\|_4\le1$ in Lemma~\ref{l:fourier} allows
us to divide by the norms of the original functions. Put
\[
 g_{i,n}=
 \begin{cases}
 f_{i,n}/\|f_i\|_4,&\|f_i\|_4>0,\\
 0,&\|f_i\|_4=0 .
 \end{cases}
\]
Then $\|g_{i,n}\|_4\le1$ and, with the same $\mu$ and $q$ as
in Theorem~\ref{t:entropy},
\[
        \psi_n\sum_i f_i=\sum_i f_{i,n}
                         =\sqrt\mu\sum_i\sqrt{q_i}\,g_{i,n}.
\]
Consequently neither the masses nor their entropy depend on $n$.
Applying Lemma~\ref{l:fourier} and Theorem~\ref{t:gram} with $B$
in place of $A$ and using \eqref{e:stable}, we obtain
\[
   \left\|\psi_n\sum_i f_i\right\|_4^4
       \le2080B^2 M^2\mu^2(1+\HH(q)).
\]
For fixed $B$ we first let $n\to\infty$, using the $L_4$
convergence in Step~2. The resulting estimate holds for every
$A<B<B_0$ with the same $M$. Letting $B\downarrow A$ proves
\eqref{e:entropy}.
\end{proof}

\section{Proof of Theorem \texorpdfstring{\ref{t:grid}}{1.1}}\label{s:grid}

\subsection{The upper estimate}
We first justify the change of variables in Section~\ref{s:intro}.
For a finite family of closed frequency sets the set of admissible
nonnegative constants in the decoupling inequality is nonempty by
the triangle inequality and the Cauchy--Schwarz inequality. It is
closed since we can take a limit in the inequality for each fixed
family of functions. Thus the least constant exists.

For $R>0$ put $S=\diag(R,R,R^2)$ and $f^S(X)=f(SX)$. Since
$\det S=R^4$, a change of variables gives
\[
 \|f^S\|_4^4=R^{-4}\|f\|_4^4,\qquad \|f^S\|_4=R^{-1}\|f\|_4 .
\]
We also have, for $f\in L_4(\R^3)$,
\Be\label{e:dilate}
              \supp\wh{f^S}=S(\supp\wh f).
\Ee
To verify this in the sense of distributions, take
$u\in C_c^\infty(\R^3)$. Since $S$ is diagonal,
$\wh{u\circ S}(Y)=R^{-4}\wh u(S^{-1}Y)$. Hence
\begin{align*}
 \langle\wh{f^S},u\rangle
   &=\int_{\R^3} f(SX)\wh u(X)\dd X\\
   &=\int_{\R^3} f(Y)R^{-4}\wh u(S^{-1}Y)\dd Y
     =\langle\wh f,u\circ S\rangle .
\end{align*}
If $\supp u$ misses $S(\supp\wh f)$, then
$\supp(u\circ S)=S^{-1}(\supp u)$ misses $\supp\wh f$. This gives
one inclusion in \eqref{e:dilate}. Applying it to $f^S$ and $S^{-1}$
gives the reverse inclusion. Thus the dilation takes admissible
families onto admissible families for the dilated caps. It multiplies
both sides of \eqref{e:dec} by $R^{-1}$ and preserves the best constant.

Taking $R=N$, we have $N^2\tau-|N\xi|^2=N^2(\tau-|\xi|^2)$.
It follows from \eqref{e:cap} and \eqref{e:dilate} that
$D_\square(N,H)$ is also the best constant for the caps
\Be\label{e:enlarged}
       \big\{(\xi,\tau):\xi\in b+[0,1]^2,\quad
                         \big|\tau-|\xi|^2\big|\le H\big\},
                  \qquad b\in\B_N .
\Ee
For every $A\ge1$ a disc of radius $64A$ projects onto intervals
of length $128A$ on the two coordinate axes. Each interval contains
at most $128A+2$ integers. Thus \eqref{e:pack} holds for $\B_N$
with $M=(128A+2)^2$, independently of $N$. Since
$\HH(q)\le\log(N^2)=2\log N$, Theorem~\ref{t:entropy} gives
\[
         D_\circ(N,A)^4\le2080 A^2(128A+2)^4(1+2\log N).
\]
Now take $A=\max\{4,2H\}$. Each cap in \eqref{e:enlarged}
is contained in $\CC_A(b)$, since $|\xi-b|\le\sqrt2\le A/2$
and $H\le A/2$. Hence $D_\square(N,H)\le D_\circ(N,A)$ for
this choice of $A$, proving the two upper bounds.

\subsection{From points to functions}
For the lower estimate we first show that every exact relation
among a finite set of differences can be realized in the fourth
moment of a sum of functions. In the following lemma the numbers
$q_i$ need not add up to one.

\begin{lemma}\label{l:real}
Let $a_i\in\R^3$, $i\in I$, and let $\mathcal U_i$ be a neighborhood
of $a_i$. There exist Schwartz functions $g_i$ with
$\supp\wh g_i\subset\mathcal U_i$ and $\|g_i\|_4^2=t>0$ independent
of $i$, such that for all $q_i\ge0$,
\Be\label{e:real}
  \left\|\sum_i\sqrt{q_i}\,g_i\right\|_4^4
            =t^2\sum_{a_i-a_j=a_k-a_l}(q_iq_jq_kq_l)^{1/2}.
\Ee
\end{lemma}

\begin{proof}
We shall choose the $g_i$ so that the products $g_i\overline{g_j}$
are identical for equal differences $a_i-a_j$ and orthogonal in
$L_2$ for distinct differences. For the first property we take
translates of a single function in frequency space. For the second
we make its support sufficiently small.

Let $\Lambda=\{a_i-a_j:i,j\in I\}$. Choose $\varepsilon>0$ so
that the closed ball of radius $\varepsilon$ about $a_i$ lies in
$\mathcal U_i$ for each $i$ and
\[
                 4\varepsilon<|\eta-\eta'|
        \qquad(\eta,\eta'\in\Lambda,\ \eta\ne\eta').
\]
This is possible since both $I$ and $\Lambda$ are finite. If
$\Lambda$ is a singleton the second condition is empty.

Choose a nonzero $\phi\in C_c^\infty(\R^3)$ supported in the ball
of radius $\varepsilon$ about zero and define
\[
            \wh g_i(z)=\phi(z-a_i),\qquad \psi=\F^{-1}\phi .
\]
Substituting $w=z-a_i$ in the Fourier inversion formula, we get
\[
 g_i(X)=e^{2\pi i a_i\cdot X}
           \int_{\R^3}\phi(w)e^{2\pi i w\cdot X}\dd w
       =e^{2\pi i a_i\cdot X}\psi(X).
\]
Thus $\|g_i\|_4^2=\|\psi\|_4^2=:t>0$ for every $i$, and
\[
 g_i(X)\overline{g_j(X)}
    =e^{2\pi i(a_i-a_j)\cdot X}|\psi(X)|^2 .
\]
In particular the product depends only on $a_i-a_j$. Moreover,
$\wh{\overline\psi}(z)=\overline{\phi(-z)}$, so the convolution
$\wh{|\psi|^2}=\phi*\wh{\overline\psi}$ is supported in the
closed ball of radius $2\varepsilon$ about zero. It follows that
\[
 \supp\wh{g_i\overline{g_j}}
      \subset\{z:|z-(a_i-a_j)|\le2\varepsilon\}.
\]
The balls corresponding to distinct differences are disjoint by
our choice of $\varepsilon$. Hence by Plancherel's theorem
\[
 \int_{\R^3}g_i\overline{g_j}\,\overline{g_k}g_l\dd X
    =\begin{cases}
       t^2,&a_i-a_j=a_k-a_l,\\
       0,&a_i-a_j\ne a_k-a_l .
     \end{cases}
\]
Indeed, in the first case the integrand is $|\psi|^4$. Expanding
the square in
\[
 \left\|\sum_i\sqrt{q_i}\,g_i\right\|_4^4
   =\left\|\sum_{i,j}\sqrt{q_iq_j}\,g_i\overline{g_j}\right\|_2^2
\]
now gives \eqref{e:real} for every choice of the weights.
\end{proof}

\subsection{Counting rectangles in the grid}
Taking $a_i=\lift b_i$ in Lemma~\ref{l:real} gives exactly the sum
considered in Theorem~\ref{t:rect}. For completeness we give a direct
count for the lower bound on the grid. The point is to count a
comparable number of rectangles for each of a logarithmic number
of choices of scale.

\begin{lemma}\label{l:grid}
Let $\mathcal N_N$ be the number of ordered quadruples
$(b_1,b_2,b_3,b_4)\in\B_N^4$ satisfying
$\lift b_1-\lift b_2=\lift b_3-\lift b_4$. Then
\Be\label{e:gridcount}
             \mathcal N_N\ge \frac{N^4(1+\log N)}{300000}.
\Ee
\end{lemma}

\begin{proof}
For $1\le N<5$ it suffices to count the $N^4$ quadruples with
$b_1=b_3$ and $b_2=b_4$. Suppose henceforth that $N\ge5$. Let
$B=2^m$ be the largest power of two such that $5B\le N$.

\smallskip
\noindent\emph{Construction at a fixed scale.}
For $0\le k\le m$ put $D=2^k$ and $s=B/D$. We start with a pair
of perpendicular integer vectors $(a,b)$ and $(-b,a)$ and multiply
them by positive integers $j$ and $\ell$, respectively. We choose
the six integer parameters in the ranges
\[
 \begin{gathered}
   0\le u,w<B,\qquad D\le a,b<2D,\\
   1\le j,\ell\le s,\qquad \gcd(j,\ell)=1 .
 \end{gathered}
\]
The scale $D$ measures
the size of the vector $(a,b)$ before multiplication. There are
$D^2$ choices for $(a,b)$ and, before imposing coprimality,
$(B/D)^2$ choices for the multipliers. Their product is independent
of $D$.

Put $P=(2B+u,w)$, $h=j(a,b)$ and $v=\ell(-b,a)$. Denote by
$\RR_k$ the set of ordered quadruples so obtained from
\Be\label{e:four}
       b_4=P,\qquad b_3=P+h,\qquad b_2=P+v,\qquad b_1=P+h+v .
\Ee
Each of $ja,jb,\ell a,\ell b$ is less than $(B/D)2D=2B$.
The shift by $2B$ in the first coordinate of $P$ leaves room for
the negative first coordinate of $v$. In fact the first coordinates
of the four vertices lie between $2B+u-\ell b$ and $2B+u+ja$,
and the second coordinates between $w$ and $w+jb+\ell a$.
Both intervals are contained in $[0,5B)$. Thus the four vertices
belong to $\B_N$. Since $b_1-b_2=b_3-b_4=h$ and
$b_1-b_3=b_2-b_4=v$, the computation following \eqref{e:exact} gives
\[
     |b_1|^2-|b_2|^2-|b_3|^2+|b_4|^2=2h\cdot v=0 .
\]
Thus every member of $\RR_k$ is counted by $\mathcal N_N$.

To see the two ways in which a rectangle could be counted twice,
fix $P$ and take $B\ge8$. Without the coprimality condition the
three choices
\[
 (a,b,j,\ell)=(2,2,3,3),\quad (3,3,2,2),\quad (6,6,1,1)
\]
all give $h=(6,6)$ and $v=(-6,6)$. The first two choices belong
to the scale $D=2$ and the third to $D=4$. Of these three
representations only the last has coprime multipliers.

\smallskip
\par\noindent\begin{minipage}{\linewidth}
\noindent\emph{Uniqueness at a fixed scale.}
Given an ordered quadruple in $\RR_k$, we recover
$P=b_4$, $h=b_3-b_4$ and $v=b_2-b_4$. Thus $u=P_1-2B$ and
$w=P_2$. To recover the other parameters we use one coordinate
from each of the two sides. Since $\gcd(j,\ell)=1$,
\[
 \gcd(h_1,v_2)=\gcd(ja,\ell a)=a,\qquad
 \gcd(h_2,-v_1)=\gcd(jb,\ell b)=b .
\]
It follows that $j=h_1/a$ and $\ell=v_2/a$. Hence all six
parameters are uniquely determined. In particular no coprimality
condition on $a,b$ is needed.

\smallskip
\noindent\emph{Disjointness of different scales.}
The integer $\gcd(h_1,v_2)$ can be read off from the quadruple
without knowing $k$. For a member of $\RR_k$ this integer belongs
to $[2^k,2^{k+1})$. These half-open intervals are pairwise disjoint.
Consequently $\RR_k\cap\RR_{k'}=\varnothing$ for $k\ne k'$.
Combining the two conclusions, we have
\[
 \mathcal N_N\ge\#\Bigl(\bigcup_{k=0}^m\RR_k\Bigr)
    =\sum_{k=0}^m\#\RR_k
    =\sum_{k=0}^m B^2\,2^{2k}
        \sum_{\substack{1\le j,\ell\le B/2^k\\ \gcd(j,\ell)=1}}1 .
\]
The first equality uses disjointness across scales. The second
uses uniqueness at a fixed scale, with $B^2$ choices of $P$ and
$2^{2k}$ choices of $(a,b)$.
\end{minipage}\par

\smallskip
\par\noindent\begin{minipage}{\linewidth}
\emph{Counting the coprime pairs.}
For $s=B/D$, each excluded pair $(j,\ell)$ has a common divisor
$d\ge2$. There are $\lfloor s/d\rfloor$ multiples of $d$ in
$\{1,\ldots,s\}$ for each of $j$ and $\ell$. Thus the number of
excluded pairs is at most
\begin{align*}
 \sum_{d=2}^s\left\lfloor\frac{s}{d}\right\rfloor^2
    &\le s^2\sum_{d=2}^s\frac{1}{d^2}\\
    &\le s^2\sum_{d=2}^s
                   \left(\frac{2}{2d-1}-\frac{2}{2d+1}\right)
      \le\frac23s^2 .
\end{align*}
Here we used $1/d^2\le4/(4d^2-1)$ and telescoped the sum.
A pair may occur for several divisors, which is harmless in this
upper bound. There are at least $s^2/3$ admissible pairs, even
when $s=1$.
\end{minipage}\par

It follows that for every $k$,
\[
           \#\RR_k\ge B^2 D^2\cdot\frac13\left(\frac{B}{D}\right)^2
                         =\frac{B^4}{3}.
\]
Summing gives $\mathcal N_N\ge(m+1)B^4/3$. By maximality,
$5B\le N<10B$, so
\[
             1+\log N\le1+\log10+m\log2\le10(m+1).
\]
Combining this with $B>N/10$ proves \eqref{e:gridcount}.
\end{proof}

\begin{proof}[Conclusion of the proof of Theorem~\ref{t:grid}]
For the caps $\CC_A(b)$, $b\in\B_N$, we can take $a_b=(b,|b|^2)$
in Lemma~\ref{l:real}. For the square caps in \eqref{e:enlarged},
$b$ is a corner of the horizontal square. We take instead
\[
            a_b=(b+\theta,|b+\theta|^2),\qquad
            \theta=(1/2,1/2).
\]
Each point lies in the interior of the corresponding square cap
since $H>0$. The translation preserves all the required relations. Indeed,
\[
  a_b-a_{b'}=
   \big(b-b',\,|b|^2-|b'|^2+2\theta\cdot(b-b')\big).
\]
Two such differences are equal precisely when the corresponding
differences before translation are equal.

In either case let $\mathcal U_b$ be the interior of the cap
and take $q_b=1$ for all $b\in\B_N$. Since $\#\B_N=N^2$,
Lemma~\ref{l:real} gives
\[
 \left\|\sum_{b\in\B_N}g_b\right\|_4^4=t^2\mathcal N_N,\qquad
 \left(\sum_{b\in\B_N}\|g_b\|_4^2\right)^2=(N^2t)^2 .
\]
The count here is precisely the fourth moment of the exponential
sum $S_N$ in Section~\ref{s:intro}. In particular
\[
 \frac{\big\|\sum_{b\in\B_N}g_b\big\|_4^4}
      {\big(\sum_{b\in\B_N}\|g_b\|_4^2\big)^2}
    =\frac{\mathcal N_N}{N^4}
    \ge\frac{1+\log N}{300000}
\]
by Lemma~\ref{l:grid}. The radius used in Lemma~\ref{l:real}
may depend on $N$ and $H$, but the factor $t^2$ has canceled.
This proves the lower bound in \eqref{e:explicit} and, by
\eqref{e:dilate}, the same lower bound for $D_\square(N,H)^4$
with a constant independent of $H$. Together with the upper
estimate this proves Theorem~\ref{t:grid}.
\end{proof}

\section*{Use of artificial intelligence}
During the preparation of the manuscript, the authors used ChatGPT for assistance. The authors take responsibility for the mathematical arguments and the final content of the paper.

\end{document}